\documentclass[11pt]{amsart}
\usepackage{xcolor} 
\usepackage[utf8]{inputenc}
\usepackage{lmodern}
\usepackage{amsmath, amsthm, amssymb, amsfonts,bm}
\usepackage{mathrsfs}
\usepackage[normalem]{ulem}
\usepackage{hyperref}

\usepackage{verbatim} 
\usepackage{longtable}

\usepackage{mathtools}

\usepackage{tikz}
\usetikzlibrary{decorations.pathmorphing}
\usetikzlibrary{arrows.meta,intersections}
\tikzset{snake it/.style={decorate, decoration=snake}}
\usepackage{tikz-cd}
\usetikzlibrary{positioning}

\usepackage{caption}

\usepackage{tikz-cd}
\usetikzlibrary{arrows}

\theoremstyle{plain}
\newtheorem{mainthm}{Theorem}

\newtheorem{theorem}{Theorem}[section]

\newtheorem{definition}[theorem]{Definition}

\newtheorem{prop}[theorem]{Proposition}
\theoremstyle{definition}
\newtheorem{exmp}[theorem]{Example}

\newtheorem{cor}[theorem]{Corollary}
\theoremstyle{remark}
\newtheorem{rem}[theorem]{Remark}
\newtheorem{lem}[theorem]{Lemma}

\DeclareFontFamily{OT1}{rsfs}{}
\DeclareFontShape{OT1}{rsfs}{n}{it}{<-> rsfs10}{}
\DeclareMathAlphabet{\curly}{OT1}{rsfs}{n}{it}

\def\Q{\mathbb{Q}}
\def\R{\mathbb{R}}
\def\Z{\mathbb{Z}}

\def\C{\mathbb{C}}

\def\P{\mathbb{P}}

\def\O{\mathcal{O}}

\def\vp{\varphi}

\def\a{\alpha}
\def\b{\beta}

\def\k{\kappa}

\def\m{\mu}

\def\m{\mathcal}
\def\f{\mathfrak}

\def\bb{\mathbb}

\def\td{\widetilde}

\def\g{\mathfrak{g}}

\def\deg{\mathrm{deg}}

\def\Id{\mathrm{Id}}

\def\dim{\mathrm{dim}}

\def\ker{\mathrm{ker}}
\def\coker{\mathrm{coker}}
\def\Im{\mathrm{Im}}

\def\Pic{\mathrm{Pic}}
\def\Hom{\mathrm{Hom}}
\def\End{\mathrm{End}}
\def\Ext{\mathrm{Ext}}

\def\Corr{\mathrm{Corr}}
\def\CH{\mathrm{CH}}
\def\CHM{\mathrm{CHM}}
\def\pr{\mathrm{pr}}

\def\Supp{\mathrm{Supp}}
\def\Real{\mathrm{Real}}
\def\ev{\mathrm{ev}}
\def\Be{\bm{\mathrm{e}}}
\def\Bf{\bm{\mathrm{f}}}
\def\Bh{\bm{\mathrm{h}}}
\def\BM{\mathbb{M}}
\def\BW{\mathbb{W}}
\def\fP{\mathfrak{P}}

\def\Gr{\mathrm{Gr}}
\def\mgamma{M_{\gamma}}

\def\te{\widetilde{e}}
\def\tf{\widetilde{f}}
\def\wt{\mathrm{wt}}
\def\ve{\varepsilon}
\def\vp{\varphi}
\def\Irr{\mathrm{Irr}}

\newsavebox{\leftbox} \newsavebox{\rightbox}%

\NewDocumentCommand{\lrboxbrace}{s O{\{} O{\}} O{0.05\linewidth} m O{0.5\linewidth} m}{
  \begin{lrbox}{\leftbox}
    \IfBooleanTF{#1}
      {\begin{varwidth}{#4}#5\end{varwidth}}
      {\begin{minipage}{#4}#5\end{minipage}}
  \end{lrbox}
  \begin{lrbox}{\rightbox}
    \IfBooleanTF{#1}
      {\begin{varwidth}{#6}#7\end{varwidth}}
      {\begin{minipage}{#6}#7\end{minipage}}
  \end{lrbox}
  \ensuremath{\usebox\leftbox\left\{\,\usebox\rightbox\,\right\}}
}

\usepackage[backend=biber,style=alphabetic,sorting=nyt, giveninits=true,doi=false,isbn=false,url=false,maxbibnames=99]{biblatex} 
\usepackage{vmargin}
\setpapersize{A4}
\setmarginsrb{27mm}{12mm}{27mm}{12mm}%
{12mm}{10mm}{5mm}{10mm}

\usepackage{tikz}
\usepackage{lmodern}
\usetikzlibrary{decorations.pathmorphing}

\begin{document}
\title{Beauville--Mukai systems and crystals}
\author{JIA CHOON LEE}

\address{Institute of Geometry and Physics, University of Science and Technology of China, 96 Jinzhai Road, Hefei 230026 P.R. China}
\email{jiachoonlee@ustc.edu.cn,jiachoonlee@outlook.com}


\begin{abstract}
Let $S$ be a projective K3 surface containing an ADE configuration of smooth rational curves. A Beauville--Mukai system is a Lagrangian fibration given by the Fitting support map on a moduli space of stable pure dimension one sheaves on $S$. We study the irreducible components of the Lagrangian fibers of a collection of Beauville--Mukai systems over a common base. Over each point of the base, we show that these irreducible components naturally form a Kashiwara crystal. To study how these crystals vary over the base, we refine the Lie algebra action of Nakajima and Yoshioka to an action on the relative Chow motives of the Beauville--Mukai systems. The two constructions are related through a natural perfect basis in the top cohomology of the fibers. We then determine the loci over which the highest weight crystal occurs and show that they also appear as supports in the BBDG decomposition of the Beauville--Mukai systems. 

\end{abstract}

\baselineskip=14.5pt
\maketitle

\setcounter{tocdepth}{1} 

\tableofcontents

\section{Introduction}
The moduli space of sheaves on K3 surfaces has been extensively studied since the pioneering work of Mukai \cite{Mukai}, especially in the case of vector bundles. For pure sheaves of dimension one, the geometry of the moduli space is intimately related to curves on the K3 surfaces. There is a projective morphism from the moduli space of sheaves $M_0$ to the complete linear system determined by its first Chern class, defined by sending a pure dimension one sheaf to its Fitting support. When the general member of this linear system is integral, the support morphism is a Lagrangian fibration whose general fibers are abelian varieties. The resulting algebraically completely integrable system is known as the Beauville--Mukai system \cite{Mukai, Beauville}. A further motivation for studying Beauville--Mukai systems comes from their connection with Hitchin systems via the degeneration constructed by Donagi--Ein--Lazarsfeld \cite{DEL}. 

A fundamental problem is to understand the topology of the Beauville--Mukai system 
\[h_0:M_0\to B.\]
Among the natural questions are to determine the supports appearing in the Beilinson--Bernstein--Deligne--Gabber (BBDG) decomposition of $Rh_{0,*}\Q_{M_0}$ \cite{BBD} and to describe the irreducible components of the singular fibers. These two questions are closely related through Ng\^{o}'s support theorem \cite{Ngo}, recently extended to Lagrangian fibrations by de Cataldo--Kim--Schnell \cite{DKS}: every support appearing in the BBDG decomposition occurs as the support of a direct summand of the top direct image sheaf $R^{\textrm{top}}h_{0,*}\Q_{M_0}$. Then the top cohomology of each fiber has a natural basis indexed by its irreducible components. 

However, understanding these components is particularly subtle over the locus of reducible or nonreduced curves, as the sheaves with the same Fitting support may have
possible variations in multidegrees (in the reducible case) and different generic module structures (in the nonreduced case). See for instance \cite{Lopez-Martin,MRV-fine} for sheaves on reducible curves, \cite{Inaba, Drezet,Chen-Kass,Savarese,Savarese-Viviani, Yuan} for sheaves on multiple curves, \cite{DEL,dCRS,Hellmann,Bai-Fang} for the analogue of global nilpotent cones, and, particularly relevant to our work, \cite{CKLR} for compactified Jacobians of extended ADE curves. 

In this paper, we consider Beauville--Mukai systems on K3 surfaces containing an ADE configuration of smooth rational curves $C_i$. The presence of these curves allows for more complicated configurations of reducible and nonreduced curves. A natural approach to handle curves containing some of the $C_i$ is to understand how much of the sheaves $F$ supported on the curve can be understood by successively removing these rational curves. At the level of sheaves, this operation is realized by the short exact sequence 
\[ 0\to \O_{C_i}(-1)\to F\to G\to 0\]
Passing from $F$ to $G$ removes one copy of $C_i$ from the Fitting support while preserving the Euler characteristic. Conversely, one may recover sheaves supported on the original curves by taking extensions of $G$ by $\O_{C_i}(-1)$. 

However, the removal may not be possible even when $C_i$ occurs in the Fitting support of $F$. Moreover, when it is possible, there may be many ways of removing a copy of $C_i$. At the level of moduli spaces, the operations of removal and addition are encoded by the coherent system correspondences as studied by Yoshioka \cite{Yoshioka-reflection, yoshioka} (See also earlier work of Markman \cite{Markman} and Nakajima \cite{Nakajima-convolution} for vector bundles). A key feature of these correspondences is that their projections restrict to Grassmannian bundles over the appropriate Brill--Noether strata. This structure allows us to show that removal and addition become well-defined at the level of irreducible components of the fibers of the Beauville--Mukai systems. In particular, these operations endow the set of irreducible components of the fibers with a Kashiwara crystal structure. The crystal structure encodes the combinatorial rules of which successive removals are possible and how different sequences of removals relate to one another.

More generally, crystals are combinatorial structures that reflect the representation theory of Lie algebras and quantum groups. They arose around 1990 in Kashiwara's theory of crystal bases for representations of quantum groups \cite{Kashiwara90,Kashiwara91}, closely related to Lusztig's independent work on canonical bases \cite{Lusztig90}. Inspired by standard monomial theory \cite{LMS}, Littelmann developed a combinatorial realization of crystals using piecewise linear paths in the weight space \cite{Littelmann94,Littelmann95}. The equivalence of these constructions was subsequently established in \cite{Joseph,Kashiwara96}. See \cite[Chapter~1]{Bump-Schilling} for a historical account. One interesting feature of crystals is that they translate representation-theoretic questions into combinatorial ones. For example, counting crystal elements by weights recovers the classical tableau formula for weight multiplicities in $GL_n$. 

Our construction is inspired by the geometric realizations of crystals via quiver varieties. Kashiwara and Saito \cite{KS} constructed a crystal structure on the set of irreducible components of the nilpotent Lagrangian varieties introduced by Lusztig \cite{Lusztig}. Subsequently, Saito \cite{Saito} realized highest weight crystals using the irreducible components of the Lagrangian fibers over the origin in Nakajima’s quiver varieties \cite{Nakajima-KM}. Geometric realizations of tensor products of highest weight crystals were obtained by Nakajima and Malkin \cite{Nakajima-tensor,Malkin}. It is also worth mentioning that Pouchin’s construction of loop crystals on the global nilpotent cone of a weighted projective line \cite{Pouchin} is closely related to ours.

The highest weight crystals realized in Saito's work are connected. In our setting, our construction simultaneously yields a crystal structure $\m Z_b$ for each point in the base $B$. These crystals may have several connected components. Then a natural question arises: 
\begin{center}
    How does the isomorphism class of the crystal $\m Z_b$ vary as $b$ varies over $B$? 
\end{center}

For this, we take a representation-theoretic approach, which is of independent interest and also brings us back to the question of supports in the BBDG decomposition theorem. Building on Nakajima's work \cite{Nakajima-convolution}, Yoshioka \cite{yoshioka} used coherent system correspondences to construct an action of the Lie algebra associated with the ADE configuration on the direct sum of the Borel--Moore homology of the moduli spaces of stable sheaves whose first Chern classes differ by integral combinations of the curves $C_i$. We refine this construction to an action on relative Chow motives over $B$. 

The theory of relative Chow motives provides a framework for studying algebraic varieties over a common base $B$ by means of relative algebraic correspondences \cite{CH}. For a projective morphism $f: X\to B$ with $X$ smooth, one may think of its relative Chow motive as a motivic analogue of the direct image complex $Rf_*\mathbb Q_X$. The coherent system correspondences fit naturally into this framework, since the operations of removing and adding rational curves preserve the point of the common base $B$. Furthermore, working with relative Chow motives allows for other realizations, for instance in the derived category of mixed Hodge modules over $B$, a direction we do not pursue here. 

In our setting, removing rational curves gives rise to lower dimensional Beauville–Mukai systems associated with the residual curves. From the motivic perspective, although these smaller systems are generally not naturally embedded into $M_0$, the relative Chow motives of the lower dimensional Beauville–Mukai systems can be realized, up to Tate twists, as direct summands of that of the original system $h_0:M_0\to B$. In particular, the bases of these smaller systems occur as supports in the BBDG decomposition of \(h_0\).

Thus, the crystal structure on the irreducible components of the fibers and the Lie algebra action on the relative Chow motives arise from the same coherent system correspondences. We relate the two constructions through a natural perfect basis in the top cohomology of the fibers. The bases of the smaller Beauville–Mukai systems then reappear on the crystal side as the loci over which the corresponding highest weight crystals occur.

\subsection{Main results}\label{sec:main results}
Let $(S, A)$ be a polarized K3 surface containing a possibly disconnected ADE configuration of smooth rational curves $C_1, \dots, C_r$. Their classes generate a negative definite sublattice
\[ R= \bigoplus_{i=1}^r \Z[C_i]\subset \mathrm{NS}(S) \]
Fix a big and nef divisor $D_0$ orthogonal to the configuration i.e. $C_i\cdot D_0=0$ for $i=1, \dots, r$. Let $B=|D_0|$. 

\subsubsection{Coherent system correspondences}
Motivated by the operations of removing and adding copies of $C_i$ as described above, if we want to study the Beauville--Mukai system with first Chern class $D_0$, it is natural to also allow the first Chern class to vary by the integral combinations of $C_i$, while keeping the Euler characteristic fixed. For each 
\[ \gamma\in \Gamma:= \{ \gamma\in R\mid (D_0+\gamma)^2 \geq -2\},\]
let $M_{\gamma}$ be the moduli space of $A$-stable pure dimension one sheaves $F$ on $S$ satisfying 
\[ \mathrm{c}_1(F)=D_\gamma:=D_0+\gamma, \quad \chi(F)=1\]
Since the intersection pairing on $R$ is negative definite, the set $\Gamma$ is finite. Moreover, by orthogonality, we have
\[d_\gamma:= \dim M_{\gamma} = \dim M_0 + \gamma^2\leq \dim M_0\] 
with equality if and only if $\gamma= 0$. Thus $M_0$ is the unique member of maximal dimension in this collection. 

The orthogonality also allows us to treat all these moduli spaces as varieties over the common base $B$ via the morphisms:
\[ \overline{h}_{\gamma}:M_{\gamma} \to B, \quad [F]\mapsto \mathrm{FittSupp}(F)-\gamma.\]
We denote their images by $B_\gamma$ and $M_{\gamma, b}= \overline{h}_{\gamma}^{-1}(b)$. For an effective divisor $\gamma\in \Gamma$, the fiber $M_{\gamma, b}$ parametrizes sheaves with Fitting support $b+\gamma$, whereas $M_{-\gamma,b}$ parametrizes sheaves with Fitting support $b-\gamma$ and is empty unless $b$ contains $\gamma$. Therefore, by fixing a point $b\in B$ and varying $\gamma$, we can study simultaneously the moduli spaces of sheaves on $b$ and on the residual curves obtained by adding or removing copies of $C_i$  from $b$. 

The relations among these moduli spaces are encoded by the coherent system  correspondences of Yoshioka. More precisely, fix $i$ and set $E_i=\O_{C_i}(-1)$. For $\gamma, \delta\in \Gamma$ with $\delta= \gamma-C_i$, consider the moduli space of coherent systems
\[ \f{P}_{\gamma, \delta} = \{ (F,U)\mid F\in M_{\gamma}, U\subset \Hom (E_i, F) , \dim U=1 \}. \]
For each $(F, U)\in \f{P}_{\gamma, \delta}$, the evaluation map induces a short exact sequence 
\[ 0\to U\otimes E_i\to F\to F_U\to 0,\]
where $F_U$ is again stable. Moreover, if $F\in M_{\gamma, b}$ for some $b\in B$, then by additivity of Fitting supports, we have 
\[\mathrm{FittSupp}(F_U)=\mathrm{FittSupp}(F)-C_i=b+\gamma-C_i=b+\delta.\]
Thus $F_U\in M_{\delta, b}$ lies over the same point $b\in B$. Therefore we obtain a correspondence over $B$:
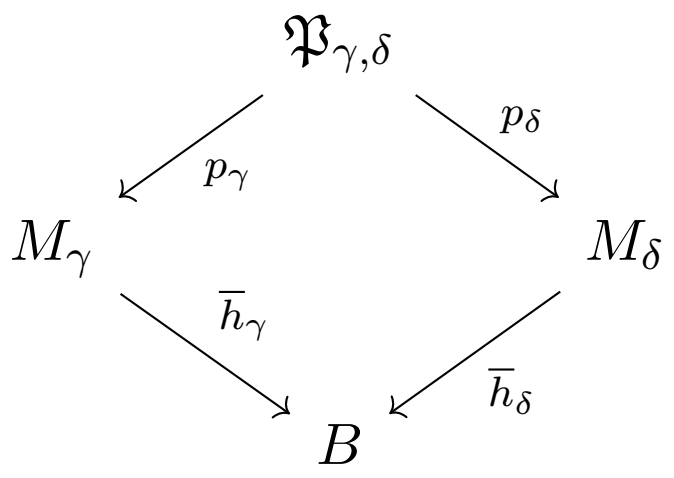
\begin{equation*}
    \begin{tikzcd}
        &\mathfrak{P}_{\gamma, \delta}\arrow[ld,"p_{\gamma}"]\arrow[rd,"p_{\delta}"]&\\
        M_{\gamma}\arrow[rd, "\overline{h}_\gamma"]&& M_{\delta}   \arrow[ld,"\overline{h}_\delta"]\\
        &B&
    \end{tikzcd}
\end{equation*}
where $p_{\gamma}$ and $p_{\delta}$ send $(F, U)$ to $F$ and $F_U$, respectively. 

\subsubsection{Crystal structure of the fibers}

In our setting, the support morphisms $\overline{h}_{\gamma}$ are Lagrangian fibrations onto their image. Our first result then shows that a crystal structure arises from the irreducible components of the Lagrangian fibers over every point of the common base $B$.

Fix $b\in B$ and let $Z\in\Irr(M_{\gamma, b})$. Write $\delta= \gamma-C_i$. Let $Z^\circ\subset Z$ be the dense open subset on which $\dim \Hom(E_i, F)$ attains its minimum. If this minimum is positive, we define
\[ \td{e}_iZ := \overline{p_{\delta}(p_{\gamma}^{-1}(Z^\circ))}\]
and show that it lies in $\Irr(M_{\delta, b})$. If this minimum is zero, we set $\td{e}_iZ=0$. Let $\td{f}_i$ be the partial inverse of $\td{e}_i$ extended by zero. 

\begin{mainthm}[Theorem~\ref{thm:crystal1}]
For every $b\in B$, the coherent system correspondences endow 
\[ \m Z_b:= \bigsqcup_{\gamma\in \Gamma}\Irr(M_{\gamma, b} )\]
with a seminormal crystal structure of the given ADE type. Its crystal operators are $\td{e}_i$ and $\tf_i$. For $Z\in \Irr(M_{\gamma, b})$ and a general $F\in Z$, we have 
\[ \wt(Z) = -\gamma, \quad \ve_i(Z) = \dim\Hom(E_i,F), \quad \vp_i(Z) = \dim \Ext^1(F, E_i) = \ve_i(Z) + D_\gamma\cdot C_i. \]
\end{mainthm}
Thus the crystal structure provides a convenient way of keeping track of successive removals of copies of $C_i$. Recall that removing a copy of $C_i$ amounts to taking the quotient of a general sheaf $F$ in the component by a subsheaf isomorphic to $\O_{C_i}(-1)$. Starting from $Z$, we may remove $C_{i_1}, \dots, C_{i_k}$ in the prescribed order precisely when 
\[\te_{i_k}\cdots\te_{i_1}Z\neq 0.\]
The crystal records which orders of removal are possible and when different orders lead to the same irreducible components. Since $\Gamma$ is finite, the removal process necessarily terminates. We call an irreducible component from which no further removal is possible a highest weight component.

Let $\Gamma^+$ denote the set of dominant weights in $\Gamma$. For $\lambda\in \Gamma^+$, let 
\[ \m H_{b, \lambda} =\{ Z\in \Irr(M_{-\lambda, b})\mid \Hom(E_i, F)=0\textrm{ for general }F\in Z\textrm{ and all }i \} \]
be the set of highest weight components of weight $\lambda$. A priori, different orders of removal may lead to different highest weight components. However, we will see in Theorem~\ref{main-thm:perfect}(3) that every connected component of the crystal graph $\m Z_b$ contains a unique highest weight vertex. In particular, the highest weight component obtained by successive removals is independent of the choices made along the way.  

For a general point $b\in B$, the crystal $\m Z_b$ consists of a single vertex. As $b$ varies, more complicated crystals appear. We would like to understand which highest weights occur and with what multiplicities.

\subsubsection{Lie algebra action on relative Chow motives}
We return to the coherent system correspondences and study them from a representation-theoretic perspective. 

Let $\f{g}$ be the split semisimple Lie algebra over $\Q$ associated with the ADE configuration. Let $\BM_\gamma$ be the relative Chow motive of $M_{\gamma}$ over $B$ (normalized by the Tate twist $\frac{1}{2}\dim M_{\gamma}$). We refer to Section~\ref{sec:relative chow motives} for background on relative Chow motives. The reader may prefer to think of $\BM_\gamma$ in terms of its Betti realization, which is the shifted direct image complex $R\overline{h}_{\gamma, *}\Q_{M_\gamma}[\dim M_{\gamma}]$.

Recall that a finite dimensional $\f{g}$-representation $V$ admits an isotypical decomposition
\[ V \cong \bigoplus_{\lambda\in P^+}V_\lambda\otimes W_\lambda \]
where $P^+$ denotes the set of dominant integral weights of $\f{g}$, $V_\lambda$ denotes the irreducible representation of highest weight $\lambda$, and the multiplicity space $W_\lambda$ can be identified with the space of highest weight vectors of weight $\lambda$ in $V$. 

Our second result refines the Lie algebra action of Nakajima \cite{Nakajima-convolution} and Yoshioka \cite{yoshioka} to an action on the relative Chow motives and establishes an analogous highest weight decomposition in this setting.
\begin{mainthm}[Theorem~\ref{thm:lie-action} and Section~\ref{sec:highest-weight-submotives}]\label{thm:main-action}
The coherent system correspondences induce an integrable action of $\f{g}$ on 
\[\BM_{\Gamma}:= \bigoplus_{\gamma\in \Gamma} \BM_{\gamma}\]
in the category of relative Chow motives over $B$. Moreover, the following hold. 
\begin{enumerate}
    \item The direct sum above is the weight decomposition for this action, with $\BM_\gamma$ corresponding to the weight $-\gamma$. 
    \item There is a $\f{g}$-equivariant decomposition 
    \[ \BM_\Gamma\cong \bigoplus_{\lambda\in \Gamma^+} V_\lambda \otimes_\Q \BW_\lambda  \]
    where $\BW_\lambda$ is the direct summand of $\BM_{-\lambda}$ characterized as the common kernel of the raising operators. We call $\BW_\lambda$ the highest weight submotive associated with $\lambda$. 
    \item For each $\lambda\in \Gamma^+$, the highest weight submotive $\BW_\lambda$ coincides with $\BM_{-\lambda}$ over a dense open subset of $B_{-\lambda}$. 
\end{enumerate}

\end{mainthm}
In general, a dominant weight of a representation need not occur as the highest weight of an irreducible summand. However, Theorem~\ref{thm:main-action}(3) shows that every dominant weight in $\Gamma$ gives rise to a nonzero highest weight submotive. 

The essential geometric arguments for the Lie algebra action are already contained in the work of Nakajima and Yoshioka. In particular, Yoshioka develops these arguments in the torsion-free case and indicates how the proof extends to the case of pure dimension one sheaves. We spell out the details in the latter case and adapt the proof to the relative setting, giving  direct proofs whenever possible. In Section~\ref{sec:absolute-relative chow motives}, we isolate the intersection-theoretic argument in its abstract form to clarify what is needed to pass from absolute to relative Chow correspondences.  

As a consequence of the Lie algebra action, we obtain the following result on the supports of the BBDG decomposition.
\begin{cor}[Corollary~\ref{cor:direct summand} and Remark~\ref{label:direct summand}]
 For every $\gamma\in \Gamma$, the relative Chow motive $\BM_\gamma$ is isomorphic to a direct summand of $\BM_0$. Hence, every support appearing in the BBDG decomposition of $R\overline{h}_{\gamma,*}\Q_{M_{\gamma}}$ also occurs in that of $R\overline{h}_{0, *}\Q_{M_0}$. In particular, \(B_\gamma\) occurs as a support in the BBDG decomposition for \(\overline h_0\) for every $\gamma\in\Gamma$.
\end{cor}

\subsubsection{Highest weight components and highest weight submotives}
We can now return to the question of how the isomorphism class of the crystal $\m Z_b$ varies with $b\in B$.

Let $i_b:b\hookrightarrow B$ denote the inclusion and $\Real_B$ the Betti realization. Applying the functor $R_b:=H^0(i_b^*\Real_B(-))$ to the Lie algebra action of Theorem~\ref{thm:main-action}, we obtain a $\f{g}$-action on the direct sum of the top cohomology of the fibers
\[V_b^0:= \bigoplus_{\gamma } H^{d_\gamma}(M_{\gamma, b}, \Q)\] 
Here we use the fact that each nonempty fiber $M_{\gamma, b}$ has pure dimension $\frac{1}{2}\dim M_\gamma$. 

Applying the same functor $R_b$ to Theorem~\ref{thm:main-action}(2), we obtain 
\[ V_b^0 \cong \bigoplus_{\lambda\in \Gamma^+}V_\lambda\otimes_{\Q} R_b(\BW_{\lambda}).\]
In particular, the highest weight submotive $\BW_\lambda$ gives rise to the space of highest weight vectors $(V_b^0)^+$ of weight $\lambda$: 
\[ R_b(\BW_{\lambda})\cong (V_b^0)^+[\lambda].\]

So far, we have seen the two notions of highest weight arising from the crystal structure and the Lie algebra action. For each $Z\in\mathcal Z_b$, let $\eta_Z$ denote the class dual to its fundamental class. Since the action on cohomology may involve additional contributions, it is not immediate that $\eta_Z$ is a highest weight vector whenever $Z$ is a highest weight component. Their relation can be described using the notion of perfect bases in the sense of Berenstein–Kazhdan \cite{Berenstein-Kazhdan}, which implies that the classes $\eta_Z$ for $Z\in \m H_{b, \lambda}$ form a basis of $(V_b^0)^+[\lambda]$. 
\begin{mainthm}[Theorems~\ref{thm:perfect basis}, \ref{thm: highest-motive-fiber} and Corollary~\ref{cor:standard-crystals}]\label{main-thm:perfect}
For every $b\in B$, the following hold. 
\begin{enumerate}
\item The basis $\bm{B}_b:=\{\eta_Z\}_{Z\in\m Z_b}$ of the $\f{g}$-representation $V_b^0$ is a perfect basis. Moreover, the associated crystal is naturally isomorphic to $\m Z_b$ via $\eta_Z\mapsto Z$.
\item For each $\lambda\in \Gamma^+$, the space of highest weight vectors of weight $\lambda$ in $V_b^0$ is given by 
\[ (V_b^0)^+ [\lambda] = \bigoplus_{ Z\in \m H_{b, \lambda}} \Q \eta_{Z}.\]
\item There is an isomorphism of crystals 
\[ \m Z_b \cong \bigsqcup_{\lambda\in\Gamma^+}
\bigsqcup_{H\in\mathcal H_{b,\lambda}}\m C(\lambda),
\]
where $\m C(\lambda)$ denotes the highest weight crystal of highest weight $\lambda$. Moreover, 
\[\m H_{b, \lambda}\neq \emptyset \iff b\in B_{-\lambda}. \] 
\end{enumerate}
\end{mainthm}
To each finite dimensional irreducible representation $V_\lambda$, one associates a highest weight crystal $\m C(\lambda)$, which is connected (see Section~\ref{sec:perfect} for a definition via perfect bases). Since a perfect basis is a weight basis, the number of vertices of weight $\mu$ in $\m C(\lambda)$ is precisely $\dim V_\lambda[\mu]$. Thus Theorem~\ref{main-thm:perfect}(3) gives the decomposition of $\m Z_b$ into its connected components. In particular, the isomorphism class of $\m Z_b$ is determined by which highest weight crystals occur and with what multiplicities.

For each $\lambda\in\Gamma^+$, let $m_\lambda(b)$ denote the multiplicity of $\m C(\lambda)$ in $\m Z_b$. By Theorem~\ref{main-thm:perfect}(2)-(3), this is also the multiplicity of $V_\lambda$ in $V_b^0$. More precisely, 
\[
m_\lambda(b)= 
\#\m H_{b,\lambda} =  \dim(V_b^0)^+[\lambda] =  \dim R_b(\BW_\lambda)
\]
In particular, $m_\lambda$ is a constructible function on $B$. 
By Theorem~\ref{main-thm:perfect}(3), its nonzero locus is precisely $b\in B_{-\lambda}$. Moreover, $m_\lambda$ is generically one on $B_{-\lambda}$ by Theorem~\ref{thm:main-action}(3) and the smoothness and connectedness of the general fiber of $\overline h_{-\lambda}$ over its image.

Thus the bases $B_{-\lambda}$ of the smaller Beauville--Mukai systems admit two further interpretations. They are precisely the loci over which the corresponding highest weight crystals occur, and each of them occurs as a support in the BBDG decomposition of $h_0:M_0\to B$.

Finally, returning to the original Beauville--Mukai system $h_0:M_0\to B$, observe that the irreducible components of $M_{0,b}$ are precisely the vertices of weight zero in $\m Z_b$. Since each copy of $\m C(\lambda)$ contributes $\dim V_\lambda[0]$ such vertices, we obtain the following lower bound (see Corollary~\ref{cor:lower-bound} and Corollary~\ref{cor:fiber-crystal})
\[
\#\Irr(M_{0,b})
=\sum_{\substack{\lambda\in\Gamma^+\\ b\in B_{-\lambda}}}
m_\lambda(b)\dim V_\lambda[0]
\geq
\sum_{\substack{\lambda\in\Gamma^+\\ b\in B_{-\lambda}}}
\dim V_\lambda[0].
\]

\subsection{Conventions}
We work over the complex numbers $\C$. All the Chow groups are taken with rational coefficients. A moduli space
indexed by a class in $R$ lying outside $\Gamma$ is understood to be empty, and its relative Chow motive to be zero.

\section*{Acknowledgements}
I would like to thank Qizheng Yin for useful discussions and raising the question of whether coherent system correspondences could be studied in the relative setting.

\section*{Use of AI}
OpenAI's Codex was used substantially in the development of this project, including the exploration of mathematical ideas and proofs as well as the refinement of the exposition. I have worked through the arguments in detail while writing the paper. The presentation here reflects my understanding of the mathematics. 

\section{Moduli spaces and coherent systems}

\subsection{Moduli spaces of pure dimension one sheaves}
As in Section~\ref{sec:main results}, let $(S, A)$ be a polarized K3 surface containing a possibly disconnected ADE configuration of smooth rational curves $C_1, \dots, C_r$. More precisely, this means that there is a possibly disconnected  Dynkin diagram $\mathscr{D}$ of type ADE  with vertex set $I=\{1, \dots, r\}$ and Cartan matrix $A_{\mathscr{D}} = (a_{ij})_{i, j\in I}$ such that 
\[C_i\cdot C_j=-a_{ij}=
\begin{cases}
-2 & \text{if } i=j,\\
1 & \text{if } i \text{ and } j \text{ are adjacent in } \mathscr D,\\
0 & \text{otherwise}.
\end{cases}
\]
Since $A_{\mathscr{D}}$ is positive definite, the classes of curves generate a negative definite lattice 
\[ R= R_{\mathscr{D}}:= \bigoplus_{i=1}^r \Z[C_i]\subset \mathrm{NS}(S). \]
We regard \(R\) as the root lattice of type \(\mathscr D\), with simple roots \(\alpha_i=[C_i]\). Its standard inner product is given by \(\langle x,y\rangle=-x\cdot y\), where \(x\cdot y\) denotes the intersection pairing. Thus the corresponding root system is \(\Phi=\{\alpha\in R\mid\alpha^2=-2\}\). Its Weyl group $W= W(\mathscr{D})$ is generated by the simple reflections
\[ s_i(\gamma) = \gamma+ (\gamma \cdot C_i)C_i \]
Assume that there exists a big and nef divisor $D_0$ such that 
\begin{equation}\label{eq: orthogonality}
    D_0\cdot C_i= 0 \quad \textrm{ for all } i
\end{equation}
\begin{rem}
This choice is motivated by the contraction $\pi:S\to\overline S$ of the ADE configuration. Indeed, the pullback of any ample divisor on $\overline S$ is big and nef and orthogonal to each $C_i$. See Section~\ref{sec:sextic K3} for an example. 
\end{rem}
For each $\gamma = \sum_{i=1}^r k_i(\gamma)C_i\in R$, let 
\[D_\gamma:= D_0+\gamma \]
By orthogonality, we have $D_\gamma^2 = D_0^2 +\gamma^2$.  Define the set 
\[\Gamma:= \{ \gamma\in R: D^2_{\gamma}+2\geq 0\} = \{ \gamma\in R: -\gamma^2\leq D_0^2+2 \} \]
The set $\Gamma$ consists of the lattice points in the closed ball with respect to the positive quadratic form $\gamma \mapsto -\gamma^2$. Moreover, $\Gamma$ contains $0$ and every root in $\Phi$. 
\begin{lem}
    The set $\Gamma$ is finite and $W$-invariant. 
\end{lem}
\begin{proof}
If we write the vector $\underline{k}(\gamma) = ( k_1(\gamma), \dots, k_r(\gamma))^t$ as a column vector, then the orthogonality \refeq{eq: orthogonality} gives 
\[ D^2_\gamma = D_0^2 - \underline{k}(\gamma)^t A_{\mathscr{D}}\underline{k}(\gamma)\]  
So, the inequality $D_{\gamma}^2\geq -2$ can be written in the form 
\[\underline{k}(\gamma)^t A_{\mathscr{D}}\underline{k}(\gamma) \leq D_0^2 +2.\]
Then the finiteness of $\Gamma$ follows from the positive definiteness of $A_{\mathscr{D}}$. 

For $W$-invariance, observe that for $w\in W$, we have
    \[ D_{w\cdot \gamma}^2 = D_0^2 + (w\cdot \gamma)^2 = D_0^2 + \gamma^2 = D_{\gamma}^2. \]
\end{proof}

We take 
\[B:=|D_0|\]
as the common base in the following way. For each $\gamma\in \Gamma$, write 
\[ \gamma = \gamma_+ - \gamma_- ,\quad\textrm{where }  \gamma_{\pm}:= \sum_i \max\{ \pm k_i(\gamma), 0\}C_i \]
and define
\[j_\gamma: |D_\gamma|\xrightarrow{+\gamma_-}|D_0+\gamma_+| \xrightarrow[\sim]{\ -\gamma_+\ } B, \quad D\mapsto D+\gamma_- - \gamma_+ = D -\gamma\]
Here the first map is a closed embedding while the second map is an isomorphism by Lemma \ref{lem:linear sys isom} below. 
\begin{lem}\label{lem:linear sys isom}
    Let $F= \sum_i f_iC_i$ be an effective divisor. Then the map
    \[|D_0|\to  |D_0+F| , \quad D\mapsto D+F\] 
    is an isomorphism i.e. $|D_0+F| = F+ |D_0|$. 
\end{lem}

\begin{proof}
    Assume $F\neq 0$. By negative definiteness, $F^2 = \sum_i f_i(F\cdot C_i)<0$, which means that there exists at least one $C_i$ with $f_i>0$ and $F\cdot C_i<0.$ By orthogonality, $(D_0+F)\cdot C_i= F\cdot C_i <0$, so $C_i$ is a fixed component of $|D_0+F|$. Hence, we can write 
    \[|D_0+F| = C_i+ |D_0+F-C_i|.\]
    By induction, it follows that $|D_0+F| = F+|D_0|$.  
\end{proof}

For each $\gamma\in \Gamma$, let $M_{\gamma} = M_A(0, D_\gamma, 1)$ denote the moduli space of $A$-stable pure dimension one sheaves on $S$ satisfying
\[ \mathrm{c}_1(F) = D_0+ \gamma, \quad \chi(F)=1.\]
The choice $\chi(F)=1$ gives the following equivalent criteria for purity and $A$-stability, which we shall use freely. 
\begin{lem}\label{lem: stability}
    Let $T$ be a coherent sheaf on $S$ with support of dimension one and $\chi(T)=1$. Then the following are equivalent:
    \begin{enumerate}
        \item $T$ is pure and $A$-stable.
        \item Every proper subsheaf $H\subset T$ has $\chi(H)\leq 0$. 
        \item Every nonzero quotient $T\twoheadrightarrow Q$ satisfies $\chi(Q)\geq 1$. 
    \end{enumerate}
    
\end{lem}

Locally, a pure dimension one sheaf $F$ on a smooth surface admits a resolution
\[
0\longrightarrow E_1\xrightarrow{\varphi}E_0\longrightarrow F\longrightarrow 0
\]
by vector bundles of the same rank. The determinant of $\varphi$ is a section of $\det E_0\otimes \det E_1^\vee\cong \det F$ whose zero divisor is the Fitting support of $F$. In particular, $[\mathrm{FittSupp}(F)] =\mathrm{c}_1(F)$. This construction is compatible with flat families and gives rise to the morphism \cite[Section 2.3]{LePotier}
\[ h_\gamma: M_\gamma \to |D_{\gamma}|, \quad [F] \mapsto \textrm{FittSupp}(F)\] 
We then define 
\[ \overline{h}_{\gamma}:= j_\gamma\circ h_\gamma:M_\gamma \to |D_\gamma| \hookrightarrow B, \quad [F]\mapsto \mathrm{FittSupp}(F)-\gamma. \]  
Therefore, all moduli spaces $M_{\gamma}$ can be regarded as $B$-schemes. 

Write $\gamma = \gamma_+ - \gamma_-$. We define 
\[B_\gamma: = \Im(\overline{h}_\gamma)\subset j_\gamma(|D_\gamma|)   = \left\{ b\in |D_0|  \,\middle|\,b \geq \gamma_- \right\} . \]

\begin{prop}\label{prop:integral}
    Suppose that $|D_\gamma|$ contains an integral curve. Then the support morphism $h_\gamma: M_\gamma\to |D_\gamma|$ is surjective and the fiber over an integral curve is a compactified Jacobian. In particular, $B_\gamma = j_\gamma(|D_\gamma|).$ 
\end{prop}
\begin{proof}
    Let $C\in |D_\gamma|$ be an integral curve and let $i:C\hookrightarrow S$ denote the inclusion. For any line bundle $L$ of degree $p_a(C)$ on $C$, the pushforward $i_*L$ is an $A$-stable pure dimension one sheaf with $\chi(i_*L)=1$. Hence, $[i_*L]\in M_\gamma$ and $h_\gamma([i_*L])=C$. Since the integral locus is open dense in $|D_\gamma|$ and the image of $h_\gamma$ is closed by the properness of $h_\gamma$, the image of $h_\gamma $ equals $|D_\gamma|$.  The description of the fiber is a standard fact. 
\end{proof}
In general, the condition $b\geq \gamma_-$ might not guarantee that the fiber $\overline{h}_\gamma^{-1}(b)$ is nonempty. In fact, $B_\gamma$ might not even be a linear subspace of $B$. We defer the description of the image $B_\gamma$ to Section~\ref{sec:BM systems}. 

\subsection{Coherent systems}
The main ingredient of this paper is a family of correspondences defined by coherent systems. We recall their construction in our setting, following \cite{Yoshioka-reflection}\cite{yoshioka}. Let $C$ be a smooth rational curve on $S$, possibly outside the chosen ADE configuration. In this subsection we allow $\gamma\in \mathrm{NS}(S)$ and retain the notation
\[ D_\gamma=D_0+ \gamma, \quad M_\gamma = M_A(0, D_\gamma, 1), \quad d_\gamma= D_\gamma^2+2. \]

Let $E=\O_C(-1)$ and view it as a sheaf on $S$. Then $\chi(E)=0$ and $E$ is spherical:
\[ \Hom(E, E)=\C, \quad \Ext^1(E, E)=0.\]
The following lemma is the key ingredient to preserve the stability conditions.
\begin{lem}\label{lem:second projection}
    Let $E=\O_C(-1)$ and $U\subset \Hom(E, F)$ be an $n$-dimensional subspace. 
\begin{enumerate}
    \item Suppose $F\in M_\gamma$ and its set-theoretic support $\Supp(F)$ is not contained in  $C$. Then the evaluation map $\ev_U$ induces a short exact sequence 
    \[ 0\to U\otimes E\xrightarrow{\ev_U}F \to F_U\to 0\]
    where $F_U\in M_{\gamma-nC}$ i.e. it is an $A$-stable pure dimension one sheaf. 
    \item Let $G$ be an $A$-stable pure dimension one sheaf with $\chi(G)=1$. Let $\xi$ be an extension class represented by
\[0\to U\otimes E\to F\to G\to 0,\]
 Then $F$ is $A$-stable if and only if the associated map $\partial_\xi:U^\vee \to \Ext^1(G, E)$ is injective. 
\end{enumerate}
\end{lem}
\begin{proof}
We will use the same reduction strategy for both parts. Choose a full flag $0=U_0\subset U_1\subset \cdots \subset U_n= U$ and let $L_j = U_j/U_{j-1}$. Let $\phi:U\otimes E\to F$ denote $\ev_U$ in part (1) and the given inclusion in (2). Then write 
\[ \phi_j = \phi|_{U_j\otimes E},\quad  F_j = \coker(\phi_j) \]
so that $F_0=F$. For each $j$, we have the commutative diagram with exact rows
\begin{equation}\label{diagram: reduction}
    \begin{tikzcd}
        0\arrow[r]&U_{j-1}\otimes E\arrow[r]\arrow[d]& U_j\otimes E \arrow[r]\arrow[d,"\phi_j"]&L_j\otimes E \arrow[r]\arrow[d,"\overline{\phi}_j"]&0\\
        0\arrow[r]&\Im(\phi_{j-1})\arrow[r] & F\arrow[r,"q"]&F_{j-1}\arrow[r]&0
    \end{tikzcd}
\end{equation}
where the right vertical map $\overline{\phi}_j$ is induced by $q \circ\phi_j$. When $\phi_{j-1}$ is injective, the left vertical map is an isomorphism, so the snake lemma gives $\ker(\phi_j)\cong \ker(\overline{\phi}_j)$. Whenever $\ker(\phi_j)$ vanishes, we get
\begin{equation}\label{eq: 1d ses}
0\to L_j\otimes E\xrightarrow{\overline{\phi}_j}F_{j-1}\to F_j\to 0 
\end{equation}

For (1), we prove by ascending induction  $j=0,...,n$ that $\phi_j:U_j\otimes E \to F$ is injective and $F_j$ is pure and $A$-stable. Note that $F_0 = F$ is pure and $A$-stable by hypothesis. Suppose the assertion holds for $j-1$. In particular, $\phi_{j-1}$ is injective. We check that $\overline{\phi}_j$ is nonzero. To see this, choose a vector $u_j\in U_j\setminus U_{j-1}$ which induces $f_j: \C u_j\otimes E \to U_j\otimes E \xrightarrow{\phi_j} F$. If $q\circ f_j=0$, then $f_j$ factors through $\C u_j\otimes E\to U_{j-1}\otimes E$. Since $\End(E)=\C$, this map must be of the form $a_j\otimes \Id_E$ for a unique linear map $a_j: \C u_j\to U_{j-1}$, which contradicts our choice of $u_j$. Therefore, $q\circ f_j\neq 0$ and so $\overline{\phi}_j\neq 0.$ Moreover, $\overline{\phi}_j$ is injective because $L_j\otimes E$ is a line bundle supported on the integral curve $C$. Hence, we obtain the exact sequence \eqref{eq: 1d ses}.

Since $\Supp(F)\not\subset C$, the quotient $F_j$ will still have support of dimension one. Also, $\chi(F_j)=1$ since $\chi(E)=0$. Since every nonzero quotient of $F_j$ is a nonzero quotient of $F_{j-1}$, stability of $F_{j-1}$ guarantees the quotients have positive Euler characteristic. Then it follows from Lemma~\ref{lem: stability} that $F_{j}$ is pure and $A$-stable. 

For (2), since $\phi$ is injective by hypothesis, $\phi_j$ is injective for all $j$, so the exact sequence \eqref{eq: 1d ses} holds for every $j$. In this case, $F_n=G$. It follows from \eqref{eq: 1d ses} that $F_j$ has support of dimension one and $\chi(F_j)=1$ for all $j$. By stability of $E$, we have $\Hom(G, E)=0$. Applying $\Hom(-, E)$ to the extension yields 
    \[ 0\to \Hom(F, E)\to U^\vee \xrightarrow{\partial_\xi} \Ext^1(G, E) \] 
    where we identify $\Hom(U\otimes E, E)\cong \Hom_\C(U, \End_S(E))\cong \Hom_\C(U, \C)= U^\vee$. If $F$ is stable, then $\Hom(F, E)=0$, so $\partial_{\xi}$ is injective. 

    Conversely, suppose $\partial_\xi$ is injective, so $\Hom(F, E)=0$. 
    We complete the argument by a descending induction on $j=n,\dots,1$ from $F_n=G$. Suppose that $F_j$ is $A$-stable. For a nonzero quotient $F_{j-1}\twoheadrightarrow Q$, let $J= \Im(L_j\otimes E\to Q )$. By the exactness of \eqref{eq: 1d ses}, the quotient $F_{j-1}\twoheadrightarrow Q$ descends to a quotient $F_j \twoheadrightarrow Q/J$. If $Q/J$ is nonzero, then $\chi(Q/J)\geq 1$ by the stability of $F_j$. If $J=0$, then $Q=Q/J\neq 0$, so $\chi(Q)\geq 1$ as desired. We may therefore assume that $J\neq 0$. Since $J$ is a nonzero quotient of $L_j\otimes E\cong E$, we have $\chi(J)\geq 0$ with equality only when $L_j\otimes E\to J$ is an isomorphism. Hence, if $\chi(Q)\leq 0$, it would force $E\cong J$ and $Q/J=0$ i.e. $Q=J\cong E$. However, this results in a nonzero map $F\twoheadrightarrow F_{j-1}\twoheadrightarrow Q \to E$ which contradicts the vanishing $\Hom(F, E)=0$.

\end{proof}

Fix $n>0$ and let $\delta= \gamma-nC\in \mathrm{NS}(S)$. Assume that $D_\gamma$ is not a multiple of $C$. Consider the moduli space of coherent systems \footnote{In \cite{yoshioka}, the space is denoted by $\mathfrak{P}_{E}^{(n)}(v_\gamma)$, our notation is chosen to make the classes of the source and the target of the correspondence explicit. }
\[ \mathfrak{P}_{\gamma, \gamma- nC}: = \{ (F, U)\mid F\in M_\gamma,  U\subset \Hom( E, F), \dim(U)= n\}\] 
For a pair $(F,U)\in \mathfrak{P}_{\gamma, \gamma- nC}$, Lemma~\ref{lem:second projection} gives a short exact sequence 
\[ 0\to U\otimes E \xrightarrow{\mathrm{ev}_U}F \to F_U\to 0\]
with $F_U= \mathrm{coker}(\ev_U)\in M_{\delta}$. Therefore we obtain two morphisms: 
\begin{align*}
    &p_{\gamma} : \f{P}_{\gamma, \delta} \to M_{\gamma}, \quad (F, U)\mapsto F, \\
    &p_{\delta} : \f{P}_{\gamma, \delta} \to M_{\delta}, \quad (F, U)\mapsto F_U, 
\end{align*}
\begin{lem}
If $\f{P}_{\gamma, \delta}$ is nonempty, then it is smooth of dimension $(d_\gamma +d_{\delta})/2.$ Moreover, the morphism 
\[ \iota_{\gamma, \delta}:= ( p_{\gamma}, p_{\delta} ): \f{P}_{\gamma, \delta} \to M_{\gamma}\times M_{\delta}\]
is a closed embedding.
\end{lem}
\begin{proof}
    This follows from the argument of \cite[Section~1.4, (1.43)-(1.51)]{yoshioka} 
    applied to the case of pure dimension one sheaves considered in \cite[Section 4.1]{yoshioka}, with $G=\O_S$. 
\end{proof}

We now return to the ADE configuration. Fix a vertex $i$ in the Dynkin diagram $\mathscr{D}$. Let $\gamma, \delta\in \Gamma$ and $\delta= \gamma-nC_i$, with $n>0$. Let $E_i = \O_{C_i}(-1)$. Since $D_\gamma\cdot D_0=D_0^2>0$, no sheaf in $M_\gamma$ is supported entirely on $C_i$. The following lemma shows that the coherent system correspondence is defined over the common base $B$. 

\begin{lem}
    We have $\overline{h}_{\gamma} \circ p_{\gamma} = \overline{h}_{\delta} \circ p_{\delta}$. In particular, the closed embedding $\iota_{ \gamma, \delta}$ factors through a closed embedding 
    \[ \tilde{\iota}_{\gamma, \delta}: \f{P}_{\gamma, \delta}\hookrightarrow M_{\gamma}\times_B M_{\delta}.  \]
\end{lem}
\begin{proof}
    For $(F, U)\in \f{P}_{\gamma, \delta}$, since $F$ and $F_U$ sit in the short exact sequence 
    \[ 0\to U\otimes E_i \to F\to F_U\to 0,\]
    by additivity, we have
    \begin{align*}
        \overline{h}_\gamma(F) = \textrm{FittSupp}(F)- \gamma = \textrm{FittSupp}(F_U)+nC_i - \gamma  =  \textrm{FittSupp}(F_U)-\delta = \overline{h}_{\delta}(F_U).
    \end{align*}
\end{proof}
To describe the fibers of the two projections from $\f{P}_{\gamma, \delta}$, we introduce the Brill--Noether stratification associated with $E_i$. For $F\in M_{\gamma}$, define
\[
\ve_i(F):=\dim\mathrm{Hom}(E_i,F),\qquad
\vp_i(F):=\dim\mathrm{Ext}^1(F,E_i).
\]
\begin{lem}\label{lem:vevf}
    \begin{enumerate}
        \item For $F\in M_{\gamma}$, we have 
        \[ \varphi_i(F) -\ve_i(F)=D_\gamma\cdot C_i\]
        \item For $(F,U)\in \mathfrak{P}_{\gamma, \delta}$, we have 
\[ \ve_i(F_U)= \ve_i(F)-n, \quad \vp_i(F_U) =\vp_i(F) +n \]
    \end{enumerate}
\end{lem}
\begin{proof}
    \noindent (1) Since \(\mathrm{Hom}(F,E_i)=0\) by stability, Riemann–Roch and Serre duality give

\begin{align*}
\varphi_i(F)
&=-\chi(F,E_i)+\dim\mathrm{Ext}^2(F,E_i)\\
&=D_\gamma\cdot C_i+\dim\mathrm{Hom}(E_i,F)\\
&=D_\gamma\cdot C_i+\varepsilon_i(F).
\end{align*}

    \noindent (2) Applying $\Hom(E_i, -)$ to $0\to U\otimes E_i \to F\to F_U\to 0$ yields the long exact sequence
    \[ 0\to \Hom(E_i, U\otimes E_i)\to \Hom(E_i, F)\to \Hom(E_i, F_U)\to \Ext^1(E_i, U\otimes E_i)\to ...\]
    Since $E_i$ is spherical, the long exact sequence becomes 
    \[ 0\to U\to \Hom(E_i, F)\to \Hom(E_i, F_U) \to 0\]
    This proves the first equality. The second follows from (1) since $D_\delta\cdot C_i=D_\gamma\cdot C_i+2n$.
\end{proof}
The functions $\ve_i$ and $\vp_i$ are upper semicontinuous on $M_\gamma$. By Lemma~\ref{lem:vevf}(1), they differ by a constant and hence define the same Brill-Noether stratification. We label the strata by $\ve_i$ and write 
\[M_{\gamma, i}^{\geq s} =\{ F\in M_\gamma\mid \ve_i(F)\geq s \}, \quad M_{\gamma, i}^{=s}:= M_{\gamma, i}^{\geq s}\setminus  M_{\gamma, i}^{\geq s+1}  \]
For each nonempty stratum $M_{\gamma, i}^{=s}$, we define 
\[ \mathfrak{P}^{=s}_{\gamma, \delta}:= p_{\gamma}^{-1}(M_{\gamma, i}^{=s})\]
Then the following diagram is well-defined: 
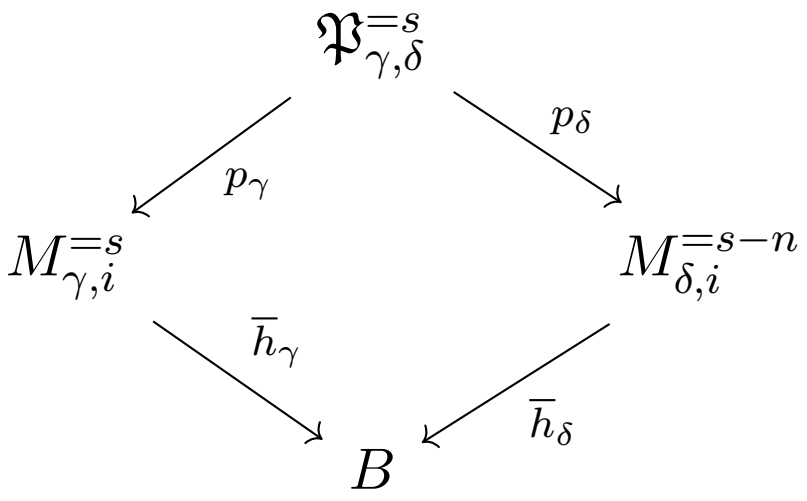
\begin{equation*}
    \begin{tikzcd}
        &\mathfrak{P}^{=s}_{\gamma, \delta}\arrow[ld,"p_{\gamma}"]\arrow[rd,"p_{\delta}"]&\\
        M_{\gamma, i}^{=s}\arrow[rd, "\overline{h}_\gamma"]&& M_{\delta,i}^{=s-n}   \arrow[ld,"\overline{h}_\delta"]\\
        &B&
    \end{tikzcd}
\end{equation*}
\begin{prop}\label{prop: grassmannian structure}
    Let $m=D_\gamma\cdot C_i$. Suppose $s\geq n$ and $s+m\geq 0$. Then $M_{\gamma, i}^{=s}\neq \emptyset$ if and only if $M_{\delta, i}^{=s-n}\neq \emptyset$. Whenever they are both non-empty, we have the following. 
    \begin{enumerate}
        \item Over $M_{\gamma, i}^{=s}$, the projection $p_{\gamma}$  is an \'{e}tale locally trivial $\Gr(n, s)$-bundle whose fiber over $F\in M_{\gamma, i}^{=s}$ is 
        \[ \Gr(n, \Hom(E_i, F)). \]
        \item Over $M_{\delta, i}^{=s-n}$, the projection $p_{\delta}$ is an  \'{e}tale locally trivial $\Gr(n,s+n+m)$-bundle whose fiber over $G\in M_{\delta, i}^{=s-n}$ is 
        \[ \Gr(n,\Ext^1(G,E_i)) \]
    \end{enumerate}
\end{prop}
\begin{proof}
Note that $\dim(\Hom(E_i, F))=s$ is constant for $F\in M_{\gamma, i}^{=s}$, so each fiber is given by 
\[p_{\gamma}^{-1}(F) = \Gr(n, \Hom(E_i, F)) \cong \Gr(n,s).\]
Similarly, for $G\in M_{\delta, i}^{=s-n}$, we have 
\begin{align*}
    \vp_i(G) = \ve_i(G) +D_\delta\cdot C_i = (s-n) +(m+2n) = s +m+n
\end{align*}
By Lemma~\ref{lem:second projection}(2), every equivalence class of extensions $0\to U\otimes E_i\to F\to G\to 0$ with stable $F$ is determined uniquely by an injection $U^\vee\hookrightarrow \Ext^1(G, E_i)$. So, 
\[p_{\delta}^{-1}(G)\cong \Gr(n, \Ext^1(G,E_i))\cong \Gr(n,s+n+m). \]

Finally, choose universal sheaves \'{e}tale locally on $M_{\gamma, i}^{=s}, M_{\delta,i}^{=s-n}$. By cohomology and base change, the spaces $\Hom(E_i, F)$ and $\Ext^1(G, E_i)$ form vector bundles on the respective charts. The preceding constructions apply in families and identify the two projections with the corresponding Grassmannian bundles. 

Since $s\geq n$ and $s+n+m\geq n$, both Grassmannians $\Gr(n, \Hom(E_i, F))$ and $\Gr(n,\Ext^1(G,E_i))$ are nonempty. Thus the two projections from $\f{P}^{=s}_{\gamma, \delta}$ are surjective onto the respective strata. Hence, $M^{=s}_{\gamma, i}$ and $M_{\delta, i}^{=s-n}$ are nonempty simultaneously. 
\end{proof}

\begin{cor}\label{cor:weyl symmetry}
Suppose $n=-D_\gamma\cdot C_i\geq 0$. Let $\delta = s_i(\gamma) = \gamma-nC_i$. 
\begin{enumerate}
    \item Then the two projections $M_{\gamma} \xleftarrow{p_\gamma}\f{P}_{\gamma, \delta} \xrightarrow{p_{\delta}}M_{\delta}$ are surjective with connected fibers.
    \item We have 
\[ M_{\gamma, i}^{=n}\cong M_{\delta, i}^{=0} \]
over $B$. 
    \item  Let $\eta= \delta- C_i$ and $U=B\setminus B_\eta$ where $B_\eta=\emptyset$ if $\eta\not \in \Gamma$. Then we have an isomorphism over $U$:
    \[ M_{\gamma}\times_B U\cong M_{\delta} \times_B U\]
    In particular, $M_{\gamma, b}\cong M_{\delta, b}$ whenever $M_{\eta, b}=\emptyset$. 
\end{enumerate}

\end{cor}
\begin{proof}
    (1) Since $m=-n$, the fibers of $p_{\gamma}$ over $M^{=s}_{\gamma, i}$ and of $p_{\delta}$ over $M^{=s-n}_{\delta, i}$ are both isomorphic to $\Gr(n,s)$. For every $s\geq n$, the fibers are nonempty and connected. As $s$ varies, $M_{\delta, i}^{=s-n}$ exhausts $M_\delta$. If $F\in M_{\gamma, i}^{=s}$, then
    \[ s= \ve_i(F) =  n + \vp_i(F) \geq n ,\] 
    so $M_{\gamma, i}^{=s}$ also exhausts $M_\gamma$ as $s$ varies. 

    \noindent(2) When $n=s$, the Grassmannian $\Gr(n,s)$ in Proposition~\ref{prop: grassmannian structure} is a point, so the two projections are isomorphisms. 

    \noindent(3) We claim that 
    \[ \overline{h_{\gamma}}(M_{\gamma,i}^{\geq n+1} )= \overline{h}_{\delta} (M_{\delta, i}^{\geq 1}) = B_\eta  \]
    Indeed, by Proposition~\ref{prop: grassmannian structure}, the projections $M_{\gamma, i}^{=s}\leftarrow \f{P}^{=s}_{\gamma, \eta}\rightarrow M_{\eta, i}^{=s-n-1}$
    are surjective for all $s\geq n+1$, so $\overline{h}_{\gamma}(M_{\gamma, i}^{\geq n+1}) = \overline{h}_{ \eta}(M_{\eta, i}^{\geq 0}) = B_{\eta}$.  Similarly, the projections $M_{\delta, i}^{=s}\leftarrow \f{P}^{=s}_{\delta, \eta}\rightarrow M_{\eta, i}^{=s-1}$ are surjective for $s\geq 1$ and all $i$. In particular, $\overline{h}_{\delta}(M_{\delta, i}^{\geq 1}) = \overline{h}_{ \eta}(M_{\eta, i}^{\geq 0}) = B_{\eta}$.

\end{proof}

\begin{rem}\label{rem:rational curves}
\begin{enumerate}
    \item The image $B_\gamma$ depends only on the Weyl orbit of $\gamma$. Indeed, since both projections in Corollary~\ref{cor:weyl symmetry}(1) are surjective over $B$, we have $B_{s_i(\gamma)}=B_\gamma$, interchanging $\gamma$ and $s_i(\gamma)$ if necessary. Thus
\[
B_{w\gamma}=B_\gamma
\qquad\text{for all }\gamma\in\Gamma,\quad w\in W.
\]
\item 
The proof of Corollary~\ref{cor:weyl symmetry}(1) applies equally to any smooth rational curve $C\subset S$ and any divisor $D\not \in \Z[C]$ with $D\cdot C=-n<0$. In this case, the two projections relate $M_A(0, D, 1)$ and $M_A(0,D-nC, 1)$ and their Fitting supports differ by $nC$. 
\end{enumerate}
\end{rem}

\subsection{Beauville--Mukai systems}\label{sec:BM systems}
The classical Beauville–Mukai integrable system arises from the relative compactified Jacobian of a complete linear system of curves on a K3 surface \cite{Mukai,Beauville}. 

Let $\gamma\in \Gamma$ and $n_\gamma := d_\gamma/2 = 1 + D_{\gamma}^2/2$. In this subsection, we determine the image $B_\gamma$ of $\overline{h}_\gamma$ and show that, whenever $n_\gamma>0$, the morphism $\overline{h}_\gamma:M_\gamma\to B_\gamma$ is a Lagrangian fibration and hence defines an algebraically completely integrable system. We shall also refer to these systems as Beauville–Mukai systems.
\begin{prop}\label{prop:half dimension}
    If $n_\gamma=0$, $M_\gamma$ is a point. If $n_\gamma>0$, then the moduli space $M_\gamma$ is a nonempty, smooth, projective  irreducible holomorphic symplectic manifold of dimension $2n_\gamma$. 
\begin{proof}
    Since $(0,D_\gamma, 1)$ is primitive, it suffices to check that $D_\gamma\cdot A>0$ by the result of Yoshioka~\cite[Corollary 3.5]{yoshioka-stabilityII}. Since $D_\gamma^2\geq-2$, Riemann-Roch yields
    \[ h^0(S, \O_S(D_\gamma)) + h^0(S, \O_S(-D_\gamma))\geq \chi(\O_S(D_\gamma)) =2+\frac{D_{\gamma}^2}{2}\geq 1 \]
    which means that either $|D_\gamma|\neq \emptyset$ or $|-D_{\gamma}|\neq \emptyset$. The latter is impossible because $D_0$ is nef and $D_0\cdot (-D_\gamma) =-D_0^2<0$. Hence, $|D_\gamma|$ contains a nonzero effective divisor and $D_\gamma\cdot A>0$ by ampleness.

\end{proof}
\end{prop}

\begin{prop}\label{prop: fibration structure}
    Let $\gamma\in \Gamma$. Then 
    \begin{enumerate}
        \item If $D_\gamma^2=-2$, then $B_\gamma$ is a point. 
        \item If $D_\gamma^2=0$, then $B_\gamma$ is a rational normal curve of degree $m_\gamma$ in its linear span in $B$, where $m_\gamma$ is  the largest positive integer dividing $D_\gamma$. 
        \item If $D_\gamma^2>0$, then $B_\gamma$ is a linear subspace of dimension $1+D_\gamma^2/2$. 
    \end{enumerate}
    In each case, the restriction of $\overline{h}_\gamma: M_\gamma \to B_{\gamma}$ to its image has connected fibers of pure dimension $n_\gamma$. Moreover, if $n_\gamma>0$, it is a Lagrangian fibration.   
\end{prop}
\begin{proof}
    If $D_\gamma^2=-2$, then $M_\gamma$ is a point by Proposition~\ref{prop:half dimension} and so is $B_\gamma$. Hence, we may assume $D_{\gamma}^2\geq 0$. 

    We first reduce to the case where $D_\gamma$ is nef. As in the preceding subsection, we allow $\gamma,\delta\in\mathrm{NS}(S)$ during the reduction. Suppose that $D_\gamma$ is not nef. Then there exists an integral curve $C\subset S$ such that $D_\gamma\cdot C=-n<0$. Since $D_\gamma$ is effective, $C$ is a fixed component of $|D_\gamma|$ with negative self-intersection. Hence, by adjunction, $C$ is a smooth rational curve. Set $\delta= \gamma-nC$. Since $D_\gamma^2\geq 0$, we have $D_\gamma\not \in \Z[C]$. By Remark~\ref{rem:rational curves}, both projections $ M_\gamma\xleftarrow{p_\gamma}\mathfrak P_{\gamma,\delta}\xrightarrow{p_\delta}M_\delta$ 
    are surjective with connected fibers, so we have 
    \[h_\gamma(M_\gamma)=nC+h_\delta(M_\delta).\]
    Therefore, for the purpose of determining the image and connectedness of the fibers, we may replace $D_\gamma$ by $D_\delta$. Note that $\delta$ need not belong to $\Gamma$, since $C$ may lie outside the chosen ADE configuration. However, we may regard $M_\delta$ as a $B$-scheme via
    \[M_\delta\xrightarrow{h_\delta}|D_\delta|\xrightarrow{+nC}|D_\gamma|\xrightarrow{j_\gamma}B.\]
    Since $M_\gamma\neq \emptyset$ and $p_\gamma$ is surjective, $M_\delta$ is also nonempty. Hence, $D_\delta$ is represented by a nonzero effective divisor. By ampleness of $A$, we must have 
    \[ 0< D_\delta\cdot A  = D_\gamma\cdot A-nC\cdot A < D_\gamma\cdot A. \] 
    Repeating this procedure, we obtain a nef divisor $P$ with $P^2= D_\gamma^2$. Write $P=D_\eta$ and let $T$ be the sum of effective divisors removed in the successive reflections. Iterating the preceding arguments yields $B_\gamma = \iota(h_\eta(M_\eta))$ where $\iota: |P|\hookrightarrow B$ is the linear embedding given by $D\mapsto j_\gamma(D+T)$.

    When $D_\gamma^2=0$, $P$ is an isotropic nef class, so $P = m_\gamma E$ such that $E$ is the smooth fiber of a genus-one fibration $f:S\to \P^1$ \cite[Proposition 3.10]{huybrechts}. Here the multiplicity is $m_\gamma$ since each reflection of $D_\gamma$ along $C$ in the reduction preserves the largest positive integer dividing the divisor class. Then by \cite[Lemma 3.1.9]{yoshioka-perverseII}, the Fitting support morphism factors as 
    \[ M_A(0, m_\gamma E, 1)\xrightarrow{q}\P^1 \xrightarrow{\iota_{m_\gamma}}|m_\gamma E|, \quad \textrm{where }\iota_{m_\gamma}(t)= m_\gamma E_t \]
    When $m_\gamma>1$, the fiber over a general member $E_{t_1}+ \cdots+ E_{t_{m_\gamma}}$ of $|m_\gamma E|$ is empty because it is disconnected while the sheaves supported on it must be stable. Moreover, for $t\in \P^1$ with $f^{-1}(t)=E_t$ being smooth, the fiber $q^{-1}(t)$ is isomorphic to the moduli space of stable vector bundles of rank $m_\gamma$ and degree one on $E_t$ which is nonempty and connected. Then the determinant map identifies this moduli space with $\Pic^{1}(E_t)\cong E_t$. Hence, $q$ is surjective by properness. Since $\iota_{m_\gamma}$ is the Veronese embedding of degree $m_\gamma$, it follows that $B_\gamma$ is a rational normal curve of degree $m_\gamma$ in its linear span.

    When $D_\gamma^2>0$, the resulting class $P$ is big and nef. Suppose $|P|$ has a fixed part $\Sigma$. Then the moving part $P-\Sigma$ is linearly equivalent to $mE$, as in the previous case, where $E$ is a smooth fiber of a genus-one fibration. In fact, $\Sigma$ is a smooth rational curve \cite[Corollary 3.15(ii)]{huybrechts} and $m\geq 2$. Since $\Sigma$ is the fixed part, the general member of $|P|$ is of the form $\Sigma+E_{t_1}+ \cdots + E_{t_m}$ which remains connected. Hence, by \cite[Theorem A]{MRV-fine}, the fiber of the Fitting support morphism over $\Sigma+E_{t_1}+ \cdots + E_{t_m}$ is a fine compactified Jacobian which is connected and nonempty. 

    If $|P|$ has no fixed part, then a general element is integral, so Proposition~\ref{prop:integral} implies that $h_\eta$ is surjective with connected general fibers. Thus, in either case, we have $B_\gamma= \iota(|P|)$ by properness and $\dim B_\gamma = \dim |P| = 1+D_\gamma^2/2$.

    In both cases, the preceding argument shows that $\overline{h}_\gamma: M_{\gamma}\to B_{\gamma}$ has connected general fibers. Consider its Stein factorization 
    \[M_\gamma\xrightarrow{q_\gamma}\widetilde B_\gamma
\xrightarrow{\nu_\gamma}B_\gamma.\]
    Since $M_\gamma$ is irreducible and the general fiber of $\overline{h}_\gamma$ is connected, the finite morphism $\nu_\gamma$ is birational. As we checked that $B_\gamma$ is smooth, $\nu_\gamma$ is an isomorphism. Hence, every fiber of $\overline{h}_\gamma$ is connected. 
    Finally, the base of $\overline{h}_\gamma$ is smooth and the fibers are connected, so the theorem of Matsushita \cite{Matsushita1,Matsushita2} implies that $\overline{h}_\gamma$ is a Lagrangian fibration. Moreover, by \cite{Matshushita-equi}, every irreducible component of every fiber is Lagrangian, hence of dimension $n_\gamma$.
\end{proof}

\begin{rem}
    For every nonzero $\gamma\in \Gamma$, we have $\mathrm{codim}_BB_\gamma =-\gamma^2/2>0$ by negative definiteness. In particular, $B_\gamma\subsetneq B$ for every nonzero $\gamma\in \Gamma$. 
\end{rem}

\subsection{Examples of K3 surfaces}\label{sec:sextic K3}
Let $\Delta\subset \P^2$ be a reduced sextic curve with a unique singular point $p$ of type $A_r$. Let $S\xrightarrow{\pi}X\xrightarrow{f}\P^2$ be the minimal resolution of the double cover branched along $\Delta$. Then $S$ is a projective $K3$ and contains smooth curves $C_1,\dots, C_r$ as the exceptional divisor of $\pi$ generating the negative-definite root lattice $R_{A_r}$. 

Let $H= (f\circ \pi)^*\O_{\P^2}(1)$. For each $n\geq 1$, take $D_0= nH$ which clearly satisfies $D_0\cdot C_i=0$ for all $i$. The divisor $nH$ is nef because it is the pullback of an ample divisor and big because $(nH)^2 = 2n^2>0$ since $H^2=2$. If $\gamma= \sum_i k_iC_i$, then $D_\gamma = nH +\gamma$ and the finite set $\Gamma$ is given explicitly as 
\[ \Gamma_n  = \left\{ \sum_{i=1}^{r} k_iC_i \,\middle|\, k_i\in \Z, \quad  \sum_{i=0}^r (k_{i+1}-k_i)^2 \leq 2n^2+2  \right\}  \]
Here we introduced the auxiliary $k_0 = k_{r+1}=0$ to obtain a closed formula from which it is clear that $\Gamma$ is finite because the difference between the successive integers $k_i$ is bounded. 

For example, for $r=2$ and $n=1$, there are 7 classes: 
\[ \Gamma_1 = \{0, \pm C_1, \pm C_2, \pm(C_1+C_2) \}.\] 
\[
\begin{tikzcd}[
  column sep={1cm,between origins},
  row sep={1.732cm,between origins},
  every arrow/.append style={no head,draw=gray!45},
  /tikz/point/.style={
    circle,minimum size=4pt,inner sep=0pt,outer sep=1pt
  },
  /tikz/dim10/.style={point,fill=orange!85!black},
  /tikz/dim8/.style={point,fill=green!50!black},
  cells={nodes={point}}
]
{} &
|[dim8,label=above:{\ensuremath{(0,1)}}]| {}
  \arrow[rr] \arrow[dl] \arrow[dr]
& {} &
|[dim8,label=above:{\ensuremath{(1,1)}}]| {}
  \arrow[dl] \arrow[dr]
& {}
\\
|[dim8,label=above:{\ensuremath{(-1,0)}}]| {}
  \arrow[rr] \arrow[dr]
& {} &
|[dim10,label=above:{\ensuremath{(0,0)}}]| {}
  \arrow[rr] \arrow[dl] \arrow[dr]
& {} &
|[dim8,label=above:{\ensuremath{(1,0)}}]| {}
  \arrow[dl]
\\
{} &
|[dim8,label=above:{\ensuremath{(-1,-1)}}]| {}
  \arrow[rr]
& {} &
|[dim8,label=above:{\ensuremath{(0,-1)}}]| {}
& {}
\end{tikzcd}
\]

\[
\textcolor{orange!85!black}{\bullet}\;\dim M_\gamma=4
\qquad
\textcolor{green!50!black}{\bullet}\;\dim M_\gamma=2.
\]

For $r=2$ and $n=2$, there are 19 classes in $\Gamma_2$. The diagram below depicts the 19 classes in $\Gamma_2$, where each point $(k_1,k_2)$ represents the class $\gamma = k_1C_1+ k_2C_2$ and its color indicates the dimension of the corresponding moduli space $M_\gamma$.

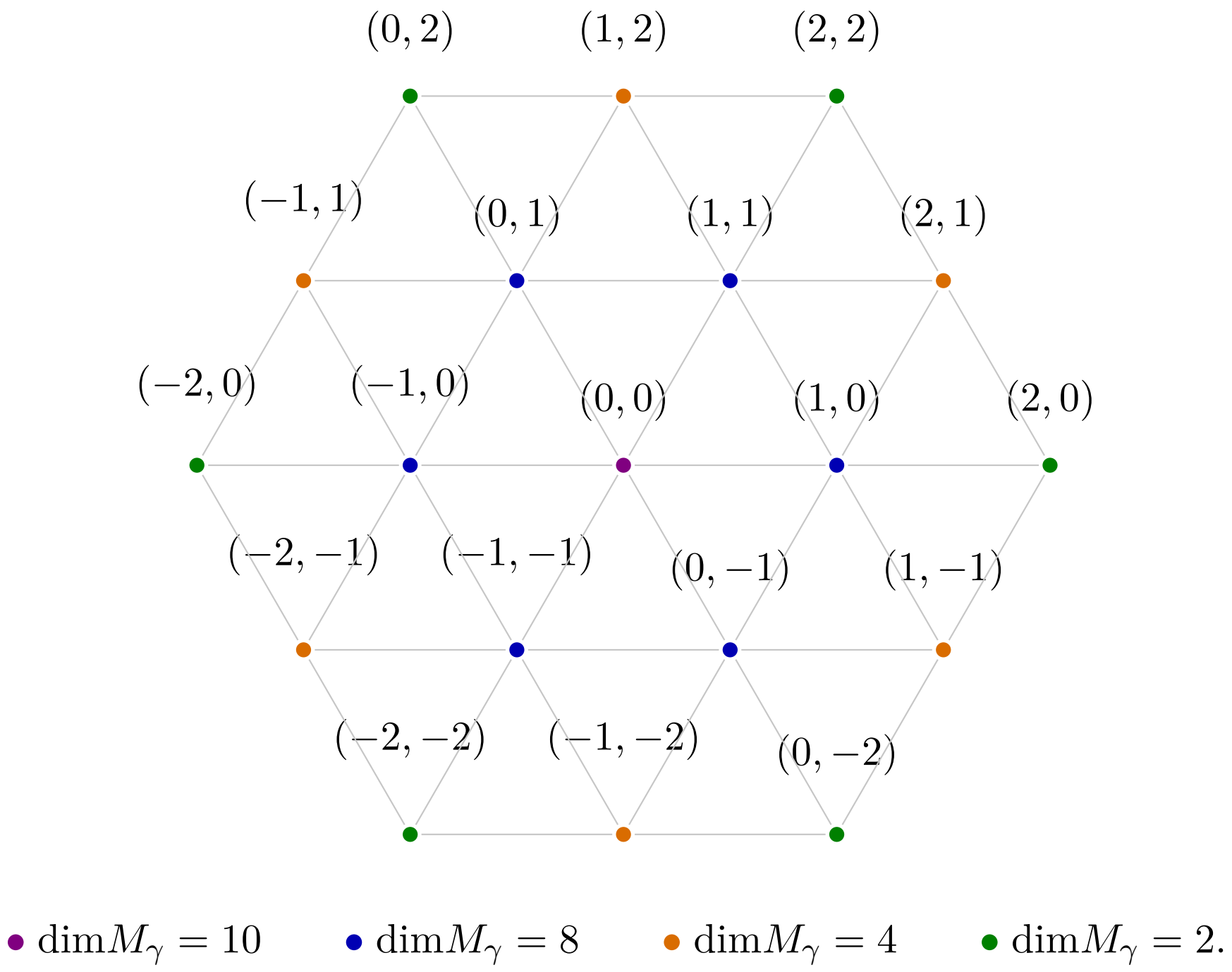
\[
\begin{tikzcd}[
  column sep={1cm,between origins},
  row sep={1.732cm,between origins},
  every arrow/.append style={no head,draw=gray!45},
  /tikz/point/.style={
    circle,minimum size=4pt,inner sep=0pt,outer sep=1pt
  },
  /tikz/dim10/.style={point,fill=violet},
  /tikz/dim8/.style={point,fill=blue!70!black},
  /tikz/dim4/.style={point,fill=orange!85!black},
  /tikz/dim2/.style={point,fill=green!50!black},
  cells={nodes={point}}
]
{} & {} &
|[dim2,label=above:{\ensuremath{(0,2)}}]| {}
  \arrow[rr] \arrow[dl] \arrow[dr]
& {} &
|[dim4,label=above:{\ensuremath{(1,2)}}]| {}
  \arrow[rr] \arrow[dl] \arrow[dr]
& {} &
|[dim2,label=above:{\ensuremath{(2,2)}}]| {}
  \arrow[dl] \arrow[dr]
& {} & {}
\\
{} &
|[dim4,label=above:{\ensuremath{(-1,1)}}]| {}
  \arrow[rr] \arrow[dl] \arrow[dr]
& {} &
|[dim8,label=above:{\ensuremath{(0,1)}}]| {}
  \arrow[rr] \arrow[dl] \arrow[dr]
& {} &
|[dim8,label=above:{\ensuremath{(1,1)}}]| {}
  \arrow[rr] \arrow[dl] \arrow[dr]
& {} &
|[dim4,label=above:{\ensuremath{(2,1)}}]| {}
  \arrow[dl] \arrow[dr]
& {}
\\
|[dim2,label=above:{\ensuremath{(-2,0)}}]| {}
  \arrow[rr] \arrow[dr]
& {} &
|[dim8,label=above:{\ensuremath{(-1,0)}}]| {}
  \arrow[rr] \arrow[dl] \arrow[dr]
& {} &
|[dim10,label=above:{\ensuremath{(0,0)}}]| {}
  \arrow[rr] \arrow[dl] \arrow[dr]
& {} &
|[dim8,label=above:{\ensuremath{(1,0)}}]| {}
  \arrow[rr] \arrow[dl] \arrow[dr]
& {} &
|[dim2,label=above:{\ensuremath{(2,0)}}]| {}
  \arrow[dl]
\\
{} &
|[dim4,label=above:{\ensuremath{(-2,-1)}}]| {}
  \arrow[rr] \arrow[dr]
& {} &
|[dim8,label=above:{\ensuremath{(-1,-1)}}]| {}
  \arrow[rr] \arrow[dl] \arrow[dr]
& {} &
|[dim8,label=above:{\ensuremath{(0,-1)}}]| {}
  \arrow[rr] \arrow[dl] \arrow[dr]
& {} &
|[dim4,label=above:{\ensuremath{(1,-1)}}]| {}
  \arrow[dl]
& {}
\\
{} & {} &
|[dim2,label=above:{\ensuremath{(-2,-2)}}]| {}
  \arrow[rr]
& {} &
|[dim4,label=above:{\ensuremath{(-1,-2)}}]| {}
  \arrow[rr]
& {} &
|[dim2,label=above:{\ensuremath{(0,-2)}}]| {}
& {} & {}
\end{tikzcd}
\]

\[
\textcolor{violet}{\bullet}\;\dim M_\gamma=10
\qquad
\textcolor{blue!70!black}{\bullet}\;\dim M_\gamma=8
\qquad
\textcolor{orange!85!black}{\bullet}\;\dim M_\gamma=4
\qquad
\textcolor{green!50!black}{\bullet}\;\dim M_\gamma=2.
\]

\section{Crystal structure of the fibers}
Fix $b\in B$ and write $M_{\gamma, b} = \overline{h}_{\gamma}^{-1}(b)$. We shall construct a crystal structure on the set 
\[ \m Z_b = \bigsqcup_{\gamma\in \Gamma}\Irr(M_{\gamma, b}). \]
Since $B_0=B$, this is a nonempty finite set. 

\subsection{Coherent systems and irreducible components}
Fix $i\in I$ and put $E_i= \O_{C_i}(-1)$. For $\delta= \gamma-C_i$, we use the same notation $p_\gamma, p_{\delta}$ for the projections of $\f{P}_{\gamma, \delta}$ and their restrictions over $b$. Thus $p_{\gamma}(F, U) = F$ and $p_\delta(F, U) = F_U$, where $F_U$ is the quotient of $F$ by $U\otimes E_i$. All closures are taken in the corresponding fibers. 

For $Z\in \Irr(M_{\gamma,b})$, denote by $\ve_i(Z)$ and $\vp_i(Z)$ the generic values of $\ve_i(F)$ and $\vp_i(F)$ on $Z$. By upper semicontinuity, 
\[ \ve_i(Z) = \min_{F\in Z} \dim \Hom(E_i, F), \quad \vp_i(Z) = \min_{F\in Z} \dim \Ext^1(F,E_i) \]
Since $\vp_i(F) - \ve_i(F)= D_\gamma\cdot C_i$ is constant on $M_\gamma$, the two minima are attained on the same dense open subset of $Z$ and 
\[ \vp_i(Z) = \ve_i(Z) + D_\gamma\cdot C_i\geq 0. \]
To define the crystal operator, we first show that the quotients of general sheaves in an irreducible component by a copy of $E_i$, whenever they exist, sweep out a dense subset of an irreducible component of the corresponding fiber. 
\begin{prop}\label{prop: pull-push}
Fix $i\in I$, $\gamma\in \Gamma$ and $Z\in \Irr(M_{\gamma, b})$. Let $\delta= \gamma-C_i$ and $s=\ve_i(Z)$. Suppose $s\geq 1$. Let $Z^\circ = Z\cap M_{\gamma, i}^{=s}$. Then 
\[ Y= \overline{p_{\delta} \left(p_\gamma^{-1}(Z^\circ)\right)} \]
is an irreducible component of $M_{\delta, b}$ with $\ve_i(Y)=s-1$ and $\vp_i(Y) = \vp_i(Z)+1$. Moreover, if we let $Y^\circ = Y\cap M_{\delta, i}^{=s-1}$, then 
\[ Z = \overline{p_{\gamma} \left(p_\delta^{-1}(Y^\circ)\right)} \]
Here $p_\gamma,p_{\delta}$ are the restrictions over $b$ and the closure is taken in the corresponding fiber. 
\end{prop}

\begin{proof}
    Let $m=D_\gamma\cdot C_i$. Since $Z^\circ$ is a dense open subset of $Z$ and $p_\gamma$ is a $\P^{s-1}$-bundle on this stratum by Proposition~\ref{prop: grassmannian structure}, the preimage $W:=p_\gamma^{-1}(Z^\circ )$ is irreducible of dimension $n_\gamma +(s-1)$. Thus the closure of the image $Y$ is an irreducible subset of $M_{\delta,b}$. On the other hand, the fibers of the restriction $p_{\delta}|_W$ lie in the $\P^{s+m}$-bundle of $p_\delta$, so 
    \[ \dim Y \geq (n_\gamma +s -1) -(s+m) = n_\gamma -m-1=n_\delta \] 
    where the last equality follows from substituting $D_\delta = D_\gamma-C_i$. By the equidimensionality of the Lagrangian fibration (Proposition~\ref{prop: fibration structure}), each component of $M_{\delta, b}$ has dimension $n_\delta$, so $Y$ is an irreducible component of $M_{\delta, b}$. Moreover, $Y$ contains the dense subset $p_{\delta}(W)$ contained in $M_{\delta,i}^{=s-1}$. Hence, $\ve_i(Y)=s-1$. 

    By construction, $p_{\delta}(p_\gamma^{-1}(Z^\circ))\subset Y^\circ$. So, we have $Z^\circ\subset p_\gamma(p_\delta^{-1}(Y^\circ))$. Since $p_{\delta}^{-1}(Y^\circ)$ is a projective bundle over the irreducible $Y^\circ$, the closure of its image under $p_\gamma$ is irreducible and contains $\overline{Z^\circ}=Z$. Hence, it must equal $Z$ since $Z$ is an irreducible component. 
\end{proof}

\begin{cor}\label{cor: bijection}
    Let $\gamma, \delta\in \Gamma$ with $\delta=\gamma-C_i$. Let $m= D_\gamma\cdot C_i$. Suppose $s\geq \max(1,-m)$, then the assignment $Z\mapsto Y$ in Proposition~\ref{prop: pull-push} induces a bijection
    \[ \theta_{\gamma, s}: \{ Z\in \Irr(M_{\gamma, b})\mid \ve_i(Z)=s \}\xrightarrow{\sim} \{Y\in \Irr(M_{\delta, b})\mid \ve_i(Y) = s-1 \} \]
\end{cor}
\begin{proof}
    The reverse construction in Proposition~\ref{prop: pull-push} gives injectivity. For surjectivity, the hypothesis $s\geq -m$ guarantees that the fibers given by $\Gr(1,s+1+m)$ of $p_\delta$ over the stratum $Y\cap M_{\delta, i}^{=s-1}$ are nonempty. Then the proof of Proposition~\ref{prop: pull-push} applies with the order of the two projections $p_\gamma, p_{\delta}$ interchanged. 
\end{proof}

\subsection{Kashiwara crystal}
We recall the definition of Kashiwara's crystal following \cite{Bump-Schilling}.  Let $\Phi$ be a root system with simple roots $\alpha_i$ and the corresponding simple coroots $\alpha_i^\vee$ indexed by $i\in I$. Write $E$ as the real span of $\Phi$ and denote its weight lattice as 
\[ P = \{ \lambda \in E\mid  \langle \lambda, \a_i^\vee\rangle \in \Z \textrm{ for every }i\in I \}\]

\begin{definition}\label{def: crystal}
A crystal of type $\Phi$ is a nonempty set $\m C$ together with maps
\[\wt: \m C\to P, \quad \te_i, \tf_i:\m C\to \m C\sqcup \{0\}, \quad \ve_i, \vp_i:\m C\to \Z\sqcup \{-\infty\} \]
where $i\in I$ and $0\not \in \m C$ is an auxiliary element, satisfying the following conditions: 
\begin{enumerate}
    \renewcommand{\theenumi}{C\arabic{enumi}}
    \renewcommand{\labelenumi}{(\theenumi)}
    \item\label{ax:crystal-arrows}  If $x, y\in \m C$, then $\te_i(x) = y$ if and only if $\tf_i(y)=x$. In this case, it is assumed that 
    \[ \wt(y) = \wt(x) + \alpha_i, \quad \ve_i(y) = \ve_i(x)-1, \quad \vp_i(y) = \vp_i(x)+1 .\]
    \item\label{ax:crystal-weight}  $\vp_i(x) = \ve_i(x)+ \langle \wt(x), \alpha_i^\vee\rangle$ for all $x\in \m C$ and $i\in I$. 
    \item\label{ax:crystal-zero} If $\vp_i(x)= -\infty$, then $\te_i(x) =\tf_i(x)= 0$.     
\end{enumerate}
\end{definition}
The map $\wt$ is called the weight map. The operators $\te_i$ and $\tf_i$ are called the Kashiwara or crystal (raising and lowering, respectively) operators. The maps $\vp_i$ and $\ve_i$ are called the string lengths. The crystal $\m C$ is called seminormal if 
\[\vp_i(x) = \max\{ k\in \Z_{\geq 0}\mid  \tf_i^k(x)\neq 0\}, \quad \ve_i(x)=\max\{k\in \Z_{\geq 0}\mid \te_i^k(x)\neq 0 \} , \quad \forall i\in I \]
Therefore, for a seminormal crystal, $\vp_i(x)$ counts how many steps one can apply the operator $\tf_i$ and $\ve_i(x)$ counts how many steps one can apply $\te_i$. 

We now return to the root system $\Phi$ of the curve configuration $\mathscr{D}$ with index set $I$. Its simple roots are $\alpha_i = [C_i]$ for $i\in I$ and its real span is $E=R_{\mathscr{D}}\otimes \R$, equipped with the inner product $\langle x, y\rangle  = -x\cdot y$. Since $C_i^2=-2$, we have $\a_i^\vee = 2\a_i/\langle \a_i, \a_i \rangle = \a_i$ and $\langle\lambda , \a_i^\vee\rangle  = -\lambda \cdot C_i$ and 
\[ P = \{ \lambda \in E \mid  \lambda \cdot C_i\in \Z \textrm{ for every }i\in I \}\]

For $Z\in \Irr(M_{\gamma, b})\subset \m Z_b$, define $\wt(Z)= -\gamma$, so that passing to a quotient by $E_i$ raises the weight by $\alpha_i$. We also define
\[\te_i(Z) = \begin{cases}
\theta_{\gamma, \ve_i(Z)}(Z), &\ve_i(Z)>0,\\
0, &\ve_i(Z)=0,
\end{cases}\qquad  \tf_i(Z)= \begin{cases}
\theta^{-1}_{\gamma+C_i, \ve_i(Z)+1}(Z), &\vp_i(Z)>0,\\
0, &\vp_i(Z)=0,
\end{cases} \]
where the maps $\theta_{\gamma, \ve_i(Z)}, \theta^{-1}_{\gamma+C_i, \ve_i(Z)+1}$ are the bijections defined in Corollary~\ref{cor: bijection}. Note that  $\vp_i(Z)= \dim \Ext^1(F, E_i)\geq 0$ for a general $F\in Z$, so $\tf_i(Z)$ is defined for all $Z$. 

\begin{theorem}\label{thm:crystal1}
Fix $b\in B$. The set of irreducible components $\m Z_b$ together with the maps $\wt, \te_i, \tf_i, \ve_i, \vp_i$ defined above forms a seminormal crystal of type $\Phi$. 
\end{theorem}
\begin{proof}
    For $Z\in \Irr(M_{\gamma,b})$, the weight $-\gamma$ belongs to $P$ and represents the weight $\lambda_\gamma$ of the corresponding summand of $V_b^0$. Indeed, since $D_0\cdot C_i=0$, we have
    \[ \langle \wt(Z), \alpha_i^\vee\rangle = -(-\gamma\cdot C_i) = D_\gamma\cdot C_i = \lambda_{\gamma}(h_i).\]
    Note that this term is also $\vp_i(Z)- \ve_i(Z)$ by construction, so \ref{ax:crystal-weight} holds. If $Y=\te_i(Z)\neq 0$, then $Y\in \Irr(M_{\gamma-C_i, b})$ means that $\wt(Y)= -(\gamma-C_i )= \wt(Z) + \alpha_i$. The rest of \ref{ax:crystal-arrows} is provided by Corollary~\ref{cor: bijection}. Since the codomain of $\varphi_i$ is $\Z$, \ref{ax:crystal-zero} is vacuous. 

    Seminormality follows by observing that the set $\m Z_b$ is finite and the endpoints have vanishing $\ve_i$ and $\vp_i$: if $\te_i(Z)=0$, then $\ve_i(Z)=0$; if $\tf_i(Z)=0$, then $\vp_i(Z)=0$. So, $\ve_i(Z)$ and $\vp_i(Z)$ count exactly the number of steps one can apply $\te_i$ and $\tf_i$ by the property~\ref{ax:crystal-arrows}.
\end{proof}

\subsection{Highest weight components}
Fix $b\in B$. We call an irreducible component $Z\in \m Z_b$ a highest weight component if $\te_i(Z) = 0$ for every $i\in I$. By Theorem~\ref{thm:crystal1}, this is equivalent to $\ve_i(Z)=0$ for all $i$. In this case $\langle \wt(Z), \a_i^\vee\rangle = \vp_i(Z)\geq 0$, so that $\wt(Z)$ belongs to 
\[ \Gamma^+ = \{ \lambda\in \Gamma \mid  -\lambda \cdot C_i\geq 0\textrm{ for every }i\in I\} \]
For each $\lambda\in \Gamma^+$, let 
\[ \m H_{b,\lambda} = \{ Z\in  \Irr(M_{-\lambda, b})\mid  \ve_i(Z)=0 \textrm{ for every }i\in I \}\]
and denote the set of all highest weight components as 
\[ \m H_b = \bigsqcup_{\lambda\in \Gamma^+}\m H_{b, \lambda}.\]

\begin{rem}
The highest weight components can also be characterized in terms of the contraction of the ADE configuration $\pi:S\to \overline{S}$. A component $Z$ is highest weight when a general sheaf $F\in Z$ contains no nonzero subsheaf $K$ with $R\pi_*K=0$. One direction is immediate.  If $E_i\to F$ is a nonzero map, it is injective by the purity of $F$. Then the image of $E_i$ will have $R\pi_*E_i=0$  since $H^0(\P^1, \O(-1)) = H^1(\P^1, \O(-1))=0$. Conversely, by \cite[Theorem 7.13]{Bodzenta-Bondal}, if a nonzero subsheaf $K$ of $F$ satisfies $R\pi_*K=0$, then $K$ contains some $E_i$. 
\end{rem}

\begin{prop}\label{prop:subsheaf description}
    Let $F\in M_{\gamma}$. For each $i$, denote by $K_i(F)\subset F$ the subsheaf of $F$ annihilated by the ideal of the reduced curve $C_i$. If $K_i(F)\neq 0$, then 
    \[K_i(F) \cong \bigoplus_{j=1}^k\O_{C_i}(a_j), \quad a_j\leq -1 \textrm{ for every }j.\]
    Moreover, we have $ \ve_i(F) = \# \{j\mid a_j=-1\}$. 
\end{prop}

\begin{proof}
    The purity of $F$ guarantees that $K_i(F)$ is locally free on $C_i$. Since $C_i\cong \P^1$, there is a splitting into line bundles: 
    \[ K_i(F) \cong \bigoplus_{j=1}^k \O_{C_i}(a_j)\]
    By Lemma~\ref{lem: stability}, each summand as a subsheaf of the stable sheaf $F$ must have $\chi(\O_{C_i}(a_j))= a_j+1\leq 0$. 
    Note that every map $E_i\to F$ factors through $K_i(F)$. It follows that 
    \[ \Hom_S(E_i, F) \cong \Hom_{C_i}(\O_{C_i}(-1), K_i(F)) \cong H^0(C_i, K_i(F)(1))  \]
    Taking the dimensions gives the desired equality. 
\end{proof}

\begin{cor}
    Fix $b\in B$ and $\gamma\in \Gamma$. Let $D=b+\gamma$. 
    \begin{enumerate}
        \item If $D$ contains none of the $C_i$ as a component for all $i$, then every irreducible component of $M_{\gamma, b}$ is highest weight. 
        \item If $D$ contains at least one of the curves as a component, then $Z\in \Irr(M_{\gamma, b})$ is highest weight if and only if, for a general $F\in Z$, whenever $C_i$ is a component of $D$, the line bundle summands of $K_i(F)$ have degree at most $-2$. 
    \end{enumerate}
\end{cor}
\begin{proof}
    It follows immediately from Proposition~\ref{prop:subsheaf description}. In the first case, $K_i(F)=0$ by purity of $F$ and clearly $\ve_i(F)=0$. In the second case, we have $K_i(F)\neq 0$ whenever $C_i$ is a component of $D$.  
\end{proof}

\subsection{Example}
    Consider the example from Section~\ref{sec:sextic K3} with $r=2$ and $D_0=2H$. Let $\Delta\subset \P^2$ be a reduced sextic curve with an $A_2$-singularity at $p$. Let $f\circ \pi:S\to \P^2$ be the corresponding K3 surface. Let $Q$ be a smooth conic through $p$ with intersection multiplicity $I_p(\Delta,Q)=2$ and meeting $\Delta$ transversally elsewhere. Then the pullback of $Q$ in $S$ defines a divisor $b\in |2H| =B$. Write 
    \[ b= \td{Q} + C_1+C_2\]
    where $\td{Q}$ is a smooth genus $4$ curve branched at $10$ points and unramified over $p$. The curve $\td{Q}$ meets both $C_1$ and $C_2$ separately at the two distinct points lying over $p$. 

    First, note that $M_{\gamma, b}=\emptyset$ for $\gamma = -2C_1, -2C_1-C_2, -C_1-2C_2$. By Corollary~\ref{cor:weyl symmetry}, after base change to $b$, the projections $M_{\gamma, b}\leftarrow \f{P}_{\gamma, \delta}|_b\rightarrow M_{\delta, b}$ are surjective over $B$ for $\delta= s_i\gamma$, thus the two fibers are empty simultaneously. Hence, the fibers on their Weyl orbits are empty:
    \[ M_{\gamma, b}=\emptyset, \quad \forall \gamma \in \Gamma_2\setminus \Gamma_1\]
    Now, for $\gamma = -C_1-C_2$, $M_{\gamma, b}\cong \Pic^4(\td{Q})$ since $\td{Q}$ is smooth. Since $M_{\eta, b}=\emptyset$ for all $\eta\in \Gamma_2\setminus \Gamma_1$, Corollary~\ref{cor:weyl symmetry}(3) implies that 
    \[ M_{\delta,b}\cong \Pic^4(\td{Q}), \quad \forall \delta\in \Gamma_1\setminus \{0\}\]
    i.e. where $\Gamma_1\setminus \{0\}$ is the the Weyl orbit of $-C_1-C_2$.  
    
    To identify $M_{0,b}$, we note that $b$ is an extended ADE curve of type $\tilde{A}_2$ in the sense of \cite{CKLR}. By \cite[Remark 3.14, Theorem 1.2]{CKLR}, $M_{0,b}$ consists of three irreducible components $Z_0, Z_1, Z_2$ indexed by $\td{Q}, C_1, C_2$ respectively. Then \cite[Proposition 3.21(iii)]{CKLR} says that each $Z_i$ is the closure of the locus of line bundles whose restriction has Euler characteristic 2 on the corresponding curve and $1$ on the other two. Hence, for a general $L\in Z_i$, Riemann-Roch gives  
    \[ \left( \deg(L|_{\td{Q}}), \deg(L|_{C_1}), \deg(L|_{C_2}) \right) = \begin{cases}
        (5,0,0),&i=0\\
        (4,1,0),&i=1\\
        (4,0,1),&i=2\\
    \end{cases} \]
    Moreover, \cite[Theorem 4.12(iii)]{CKLR} says that each component can be seen as a $\P^1$-bundle: 
    \[ Z_0\to \Pic^5(\td{Q}),\quad  Z_1 \to \Pic^4(\td{Q}),\quad  Z_2 \to \Pic^4(\td{Q}). \]
    On the open subset of line bundles in $Z_i$, the projections are just restriction to $\td{Q}$. 

\begin{figure}[htbp]
\centering

\definecolor{ink}{HTML}{24363D}
\definecolor{muted}{HTML}{586970}
\definecolor{mesh}{HTML}{D9E1E3}
\definecolor{siteedge}{HTML}{A9BABD}
\definecolor{first}{HTML}{126D65}
\definecolor{second}{HTML}{A14E24}
\definecolor{isolated}{HTML}{754E78}

\begin{tikzpicture}[
  x=1cm, y=1cm, color=ink,
  root/.style={
    circle,fill=ink,inner sep=0pt,minimum size=4.5pt,outer sep=1.3pt
  },
  root label/.style={font=\large,inner sep=1pt,fill=white,text=ink},
    empty site/.style={circle,fill=white,draw=ink,line width=.65pt,
    inner sep=0pt,minimum size=4.5pt
  },
    index/.style={text=ink,font=\footnotesize,fill=white,inner sep=1pt},
  central/.style={
    font=\large\boldmath,inner xsep=1.4pt,inner ysep=1.2pt,outer sep=1pt
  },
  fone/.style={
    -{Stealth[length=2.1mm,width=1.65mm]},draw=first,line width=1.12pt
  },
  ftwo/.style={
    -{Stealth[length=2.1mm,width=1.65mm]},draw=second,line width=1.12pt,
    dash pattern=on 4pt off 2pt
  },
  legend/.style={font=\small\sffamily,text=ink}
]

\begin{scope}[x={(2.50cm,0cm)},y={(-1.25cm,2.16506cm)}]
  \begin{scope}
    \clip (-2,-2)--(0,-2)--(2,0)--(2,2)--(0,2)--(-2,0)--cycle;
    \foreach \k in {-2,-1,0,1,2}{
      \draw[mesh,line width=.42pt]
        (\k,-4)--(\k,4)
        (-4,\k)--(4,\k)
        (-4,{-4+\k})--(4,{4+\k});
    }
  \end{scope}

  \foreach \a/\b/\where in {
    0/2/above,1/2/above,2/2/above,
    -1/1/above left,2/1/above right,
    -2/0/left,2/0/right,
    -2/-1/below left,1/-1/below right,
    -2/-2/below,-1/-2/below,0/-2/below}{
    \node[empty site] at (\a,\b) {};
    \node[index,\where=3pt] at (\a,\b) {$(\a,\b)$};
  }

  \node[root] (highest) at (-1,-1) {};
  \node[root] (left)    at (-1, 0) {};
  \node[root] (lower)   at ( 0,-1) {};
  \node[root] (right)   at ( 1, 0) {};
  \node[root] (upper)   at ( 0, 1) {};
  \node[root] (lowest)  at ( 1, 1) {};
\end{scope}

\draw[draw=siteedge,fill=white,line width=.6pt]
  (-.95,-1.11) rectangle (.95,1.11);
\node[central,text=second]   (z2) at (0, .69) {$Z_2$};
\node[central,text=isolated] (z0) at (0,   0) {$Z_0$};
\node[central,text=first]    (z1) at (0,-.69) {$Z_1$};
\node[font=\scriptsize,text=muted,fill=white,inner sep=1pt]
  at (0,-1.34) {$M_{0,b}$};

\draw[fone] (highest)--(lower);
\draw[ftwo] (highest)--(left);
\draw[fone] (upper)--(lowest);
\draw[ftwo] (right)--(lowest);

\draw[fone] (left)--(z1);
\draw[fone,name path=outgoing one] (z1)--(right);
\path[name path=incoming two] (lower)--(z2.south east);
\path[name intersections={of=outgoing one and incoming two,by=crossing}];

\begin{scope}[even odd rule]
  \clip (-5,-5) rectangle (5,5) (crossing) circle (2.6pt);
  \draw[ftwo] (lower)--(z2.south east);
\end{scope}
\draw[ftwo] (z2)--(upper);

\node[root label,below left=2pt]  at (highest) {$M_{-C_1-C_2,b}$};
\node[root label,above left=2pt]  at (left)    {$M_{-C_1,b}$};
\node[root label,below right=2pt] at (lower)   {$M_{-C_2,b}$};
\node[root label,below right=2pt] at (right)   {$M_{C_1,b}$};
\node[root label,above left=2pt]  at (upper)   {$M_{C_2,b}$};
\node[root label,above right=2pt] at (lowest)  {$M_{C_1+C_2,b}$};

\draw[mesh,line width=.55pt] (-5.35,-4.99)--(5.35,-4.99);
\draw[fone] (-4.95,-5.30)--(-4.30,-5.30);
\node[legend,anchor=west] at (-4.25,-5.30) {$\widetilde f_1$};
\draw[ftwo] (-3.26,-5.30)--(-2.61,-5.30);
\node[legend,anchor=west] at (-2.56,-5.30) {$\widetilde f_2$};
\node[root] at (-1.35,-5.30) {};
\node[legend,anchor=west] at (-1.20,-5.30) {$M_{\gamma, b}\cong J_4$};
\node[empty site] at (1.05,-5.30) {};
\node[legend,anchor=west] at (1.19,-5.30) {$M_{\gamma,b}=\emptyset$};
\end{tikzpicture}

\caption{The crystal $\m Z_b$ for $b=\td{Q}+C_1+C_2$. Each lattice point $\gamma$ corresponds to the weight $-\gamma$. 
  Write $J_d=\operatorname{Pic}^d(\widetilde Q)$.
  The three components $Z_0,Z_1,Z_2$ over the origin are $\mathbb P^1$-bundles
  over $J_5,J_4,J_4$ respectively.
  Their line-bundle loci are $\mathbb G_m$-torsors over the same bases.}
\label{fig:A2-fiber-crystal}
\end{figure}
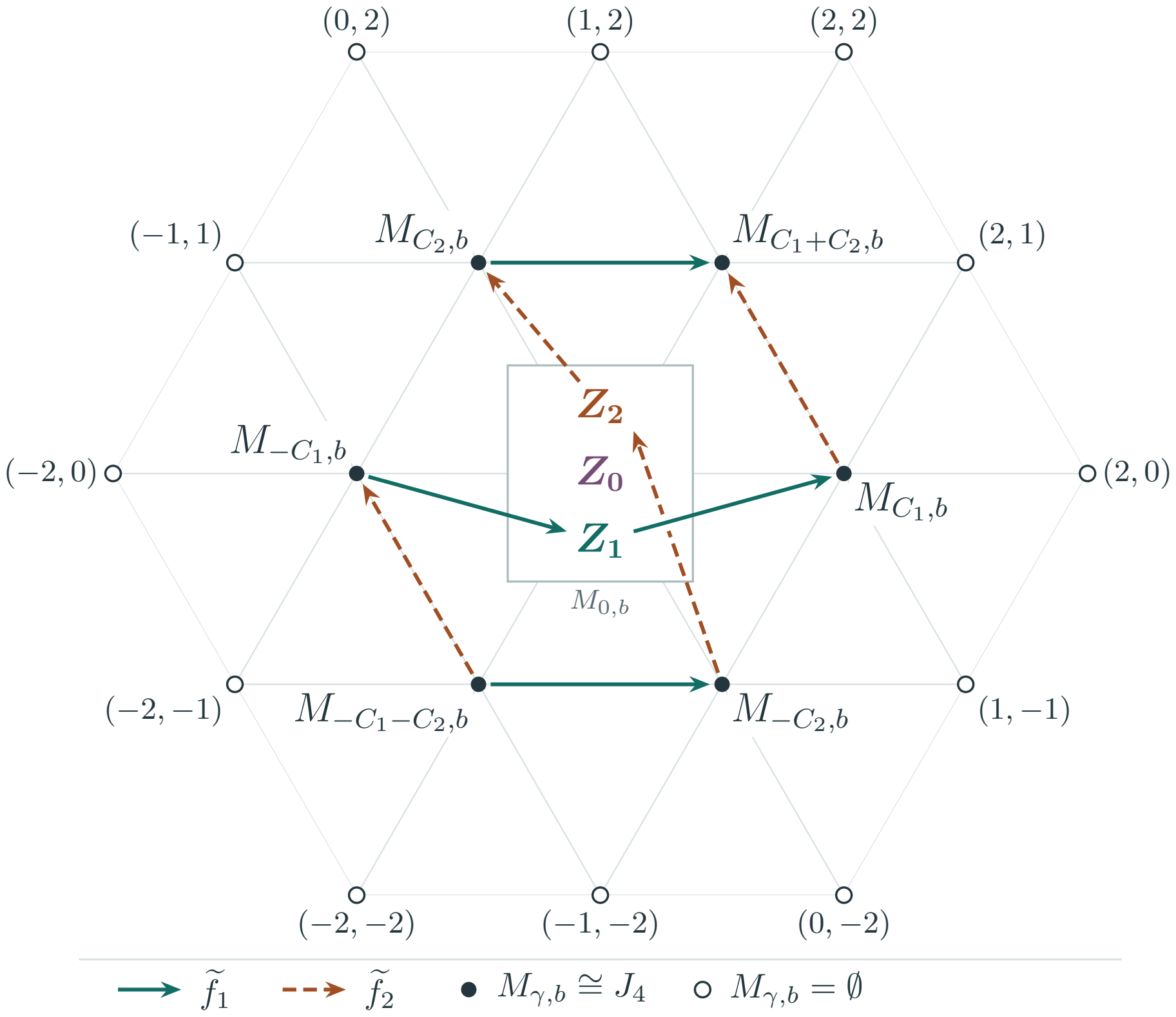

    To determine the crystal structure, we first determine the values of $\ve_i$ through Proposition~\ref{prop:subsheaf description}. For $j=0,1,2$, let  $L\in Z_j$ be a general line bundle. For each $i=1,2$, we have the short exact sequence
    \[ 0\to L|_{C_i}(-(b-C_i)) \to L\to L|_{b-C_i}\to 0 \]
    which implies that
    \[ K_i(L) \cong L|_{C_i}(-(b-C_i)) \cong  \O_{C_i}( d_i-2 )\]
    where $d_i = \deg(L|_{C_i})$. This yields $\ve_i(Z_j)= \delta_{ij}.$ For $\gamma\in \Gamma_1\setminus \{0\}$, we take a shortcut by using the fact that the crystal is seminormal. Then the emptiness of $M_{\gamma,b}$ for $\gamma\in \Gamma_2\setminus \Gamma_1$ (which guarantees the vanishing of either $\ve_i$ or $\vp_i$) together with the relation $\ve_i= \vp_i- \gamma\cdot C_i$ allows us to compute the following table.
    \begin{table}[htbp]
    \centering
    \renewcommand{\arraystretch}{1.2}
    \begin{tabular}{c|c|c|c}
        \hline
        $Z$ & $(\ve_1,\ve_2)$ & $(\vp_1,\vp_2)$
        & $(\gamma\cdot C_1, \gamma\cdot C_2)$ \\
        \hline
        $Z_0$             & $(0,0)$ & $(0,0)$ & $(0,0)$   \\
        $Z_1$             & $(1,0)$ & $(1,0)$ & $(0,0)$   \\
        $Z_2$             & $(0,1)$ & $(0,1)$ & $(0,0)$   \\
        $M_{-C_1-C_2,b}$ & $(0,0)$ & $(1,1)$ & $(1,1)$   \\
        $M_{-C_1,b}$     & $(0,1)$ & $(2,0)$ & $(2,-1)$  \\
        $M_{-C_2,b}$     & $(1,0)$ & $(0,2)$ & $(-1,2)$  \\
        $M_{C_1,b}$      & $(2,0)$ & $(0,1)$ & $(-2,1)$  \\
        $M_{C_2,b}$      & $(0,2)$ & $(1,0)$ & $(1,-2)$  \\
        $M_{C_1+C_2,b}$  & $(1,1)$ & $(0,0)$ & $(-1,-1)$ \\
        \hline
    \end{tabular}
    \caption{The string lengths and weights of the irreducible
    components in Figure~\ref{fig:A2-fiber-crystal}.}
    \label{tab:A2-fiber-crystal}
\end{table}
Finally, the only ambiguity in determining the arrows in the crystal from the weights occurs at $\gamma=0$. Since $Z_i$ is the unique irreducible component of $M_{0,b}$ with $\ve_i=1$ for each $i=1,2$, the axioms of a seminormal crystal together with the string lengths in Table~\ref{tab:A2-fiber-crystal} uniquely determine all arrows shown in Figure~\ref{fig:A2-fiber-crystal}. The highest weight components are 
\[ M_{-C_1-C_2,b}, \quad Z_0.\]

\section{Relative Chow motives and Lie algebra action}
\subsection{Relative Chow motives}\label{sec:relative chow motives}
We recall the theory of relative Chow motives of
Corti--Hanamura~\cite{CH}, following the conventions of
\cite[Section 2.2]{MSY}. Let $B$ be a smooth base variety. Let $X,Y,Z$ be smooth irreducible varieties, equipped with projective morphisms to $B$. Define the group of relative correspondences of degree $k$ by 
\[\Corr^k_B(X,Y):= \CH_{\dim Y-k}(X\times_B Y)  \]
In general, if $Y = \sqcup_\nu Y_\nu $ decomposes into irreducible components, then we set 
\[ \Corr^k_B(X,Y):= \bigoplus_{\nu} \CH_{\dim Y_\nu-k}(X\times_B Y_\nu) \]
For $\alpha\in \Corr^a_B(X,Y), \beta \in \Corr^b_B(Y,Z)$, their composition is defined as 
\[\beta \circ _B \alpha:= (\pr_{XZ})_*\Delta_Y^!(\alpha \times \beta) \in \Corr^{a+b}_B(X,Z).\] 
Here the maps are defined in the following diagram: 
\begin{equation*}
    \begin{tikzcd}
    X\times_BZ &X\times_BY\times_BZ\arrow[r] \arrow[d]\arrow[l,"\pr_{XZ}"] & (X\times_B Y)\times (Y\times_B Z)\arrow[d]\\
    &Y\arrow[r,"\Delta_Y"]&Y\times Y
    \end{tikzcd}
\end{equation*}
and $\Delta^!_Y$ is the refined Gysin homomorphism of the regular embedding $\Delta_Y$. 

The category of relative Chow motives over $B$ is denoted by $\CHM (B)$. Its objects are triples $(X,\mathfrak{p}, m)$ where $X$ is a variety smooth over $\C$ and projective over $B$, $\mathfrak{p}\in \Corr^0_B(X,X)$ is a projector (i.e. $\f{p}\circ_B\f{p}= \f{p}$), and $m\in \Z$. Morphisms between two relative Chow motives $M= (X, \f{p}, m), N= (Y, \f{q}, n)$ are given by 
\[\Hom_{\CHM(B)} ((X, \f{p}, m), (Y,\f{q}, n)) = \f{q}\circ_B \Corr^{n-m}_B(X, Y)\circ_B \f{p} \]
The category is additive, $\Q$-linear and pseudo-abelian. In particular,
every idempotent has an image. For $m\in \Z$, write $h(X)(m):=(X,[\Delta_{X/B}],m)$ and abbreviate $h(X)(0)$ as $h(X)$. 

For $f:X\to B$ and $g:Y\to B$, with $Y$ of pure dimension, the
identification
\begin{equation}\label{eq:real-Hom}
 \Hom_{\mathrm D^b_c(B,\Q)}
 (Rf_*\Q_X[u],Rg_*\Q_Y[v])
 \cong H^{\mathrm{BM}}_{2\dim Y+u-v}(X\times_B Y,\Q)
\end{equation}
is compatible with composition of correspondences
\cite[Lemmas~2.21 and~2.23]{CH}. Composing the cycle class map with
the inverse of \eqref{eq:real-Hom} gives the Betti realization functor
\[
 \Real_B:\CHM(B)\longrightarrow \mathrm D^b_c(B,\Q),\qquad
 (X,p,m)\longmapsto\Im\bigl(p_*:Rf_*\Q_X[2m]\to Rf_*\Q_X[2m]\bigr).
\]
See also \cite[(15)--(17)]{MSY}. 

We will be mainly interested in the support morphisms $\overline{h}_\gamma:M_\gamma\to B$. Recall that $n_\gamma = \frac{1}{2}\dim M_\gamma$. We define 
\[\BM_\gamma=h(M_\gamma)(n_\gamma),\qquad
\BM_\Gamma=\bigoplus_{\gamma\in\Gamma}\BM_\gamma.
\]
The purpose of this normalization is to ensure that 
\[
\mathrm{Hom}_{\mathrm{CHM}(B)}(\mathbb M_\gamma,\mathbb M_\delta)
=\mathrm{CH}_{n_\gamma+n_\delta}(M_\gamma\times_B M_\delta).
\]
so that a cycle
\[Z \in \CH_{n_\gamma+ n_{\delta}}( M_\gamma\times_B M_{\delta})= \Corr^{n_\delta -n_{\gamma}}_B(M_{\gamma}, M_\delta)\] 
of dimension half the absolute product defines a morphism between the relative motives 
\[ [Z] : \BM_\gamma \to \BM_{\delta}.\]
Moreover, $\Real_B(\BM_\gamma)=R\overline h_{\gamma,*}\Q_{M_\gamma}[d_\gamma]$.

\begin{exmp}\label{exmp: one-point motive}
Let $b\in B$. The inclusion $\{b\}\hookrightarrow B$ defines the relative Chow motive 
\[ h(\{b\}):= \left( \{b\} ,  \left[\Delta_{\{b\}/B}\right], 0 \right)\]
Then the fiber product $M_{\gamma, b}= \{b\} \times_B M_\gamma$. By definition, 
\[  \Hom_{\CHM(B)} ( h(\{b\}),\BM_{\gamma} ) = \Corr^{d_\gamma/2}_B(\{b\},M_\gamma) = \CH_{d_\gamma/2}(M_{\gamma,b})\]
In particular, an irreducible component $Z\subset M_{\gamma,b}$ of dimension $d_\gamma/2$ is equivalent to a morphism $[Z]: h(\{b\})\to \BM_{\gamma}$. Under this identification, a morphism $T: \BM_\gamma \to \BM_\delta$
acts on the top-dimensional Chow groups of the fibers by postcomposition
\[
\CH_{n_\gamma}(M_{\gamma,b}) \longrightarrow
\CH_{n_\delta}(M_{\delta,b}), \qquad
[Z] \longmapsto T[Z] := T\circ_B [Z].
\]
\end{exmp}

\subsection{Absolute and relative correspondences}\label{sec:absolute-relative chow motives}
We explain how relative composition compares with absolute
composition. As in the preceding subsection, let $X,Y,Z$ be
smooth varieties over $\C$ equipped with projective morphisms
to $B$. For this comparison, we assume in addition that $B$
is proper over $\C$. Write
$i_{XY}:X\times_B Y\hookrightarrow X\times Y$
for the natural closed embedding and similarly define
$i_{YZ}$ and $i_{XZ}$. Set
\begin{align*}
    T_B = X\times_B Y \times_B Z,\quad W_B = (X\times_B Y)\times (Y\times_B Z)\\
    T=X\times Y\times Z,\quad  W = (X\times Y)\times (Y\times Z)
\end{align*}
Then the diagram defining relative composition factors through the diagram defining absolute composition
\begin{equation*}
    \begin{tikzcd}
    X\times_BZ\arrow[d,"i_{XZ}"] &T_B\arrow[r] \arrow[d]\arrow[l,"\pr_{B}"] & W_B\arrow[d]\\    
    X\times Z &T \arrow[r] \arrow[d]\arrow[l,"\pr"] & W\arrow[d]\\
    &Y\arrow[r,"\Delta_Y"]&Y\times Y
    \end{tikzcd}
\end{equation*} 

\begin{lem}\label{lem:rel-to-abs}
    Let $\alpha\in \Corr^a_B(X,Y), \beta \in \Corr^b_B(Y,Z)$. Then 
    \[ i_{XZ, *}(\beta\circ_B \alpha) = (i_{YZ, *}\beta) \circ  (i_{XY, *}\alpha).\]
\end{lem}
\begin{proof}
    This follows from the compatibility of refined Gysin homomorphisms with proper pushforward and the functoriality
of proper pushforward (See \cite[Lemma 8.1.6]{MNP}). 
\end{proof}
However, this lemma only says that a relative composition becomes the absolute composition after pushing forward along $i_{XZ}$ to $X\times Z$, lifting from the absolute to the relative is not automatic. 

We now give two lemmas that will allow us to verify the some of the commutator relations in the relative setting.
\begin{lem}\label{lem: commutativity}
    Let $B$ be separated. Let $X, Z, Y_1, Y_2$ be smooth schemes that are proper over $B$. For $k=1,2$, let 
    \[P_k \hookrightarrow X \times_B Y_k, \quad Q_k \hookrightarrow Y_k\times _B Z\]
    be smooth pure-dimensional closed subvarieties. Set $R_k := P_k\times_{Y_k} Q_k$ and denote by $ \rho_k: R_k\to X\times_B Z$ the natural projection for $k=1,2$.
    Assume that 
    \begin{enumerate}
        \item For $k=1,2$, $R_k$ is smooth of pure dimension $\dim P_k + \dim Q_k -\dim Y_k$. 
        \item There is an isomorphism $\varphi: R_1 \xrightarrow{\sim} R_2$ such that $\rho_2\circ \varphi = \rho_1$. 
    \end{enumerate}
    Then 
    \[[Q_1 ] \circ_B [P_1] = [Q_2]\circ_B [P_2] \quad \textrm{in  } \CH_*(X\times_B Z)\] 
\end{lem}
\begin{proof}
Since $R_k$ and $P_k\times Q_k$ are smooth, the closed embedding $j_k: R_k \hookrightarrow P_k\times Q_k$ is a regular embedding of codimension $\dim Y_k$. Consider the diagram: 
\begin{equation*}
    \begin{tikzcd}
        R_k \arrow[r, "j_k"]\arrow[d]& P_k\times Q_k\arrow[d] \\
        X\times_B Y_k\times_B Z \arrow[d]\arrow[r]& (X\times_B Y_k)\times (Y_k\times_B Z)\arrow[d]\\
        Y_k\arrow[r, "\Delta_{Y_k}"] & Y_k\times Y_k
    \end{tikzcd}
\end{equation*}
where both squares are Cartesian. By \cite[Theorem 6.2.(c) and Remark 6.2.1]{fulton}, since both $\Delta_{Y_k}$ and $j_k$ are regular embeddings by assumption (1), 
\[ \Delta^! _{Y_k} ([P_k]\times [Q_k]) =  j_k^*[P_k\times Q_k] = [R_k]\]
where we implicitly identify $[R_k]$ with its pushforward
to $X\times_B Y_k\times_B Z$.
By \cite[Theorem 6.2.(a)]{fulton}, we obtain
\[ [Q_k]\circ_B [P_k ]= \rho_{k, *}[R_k] \]
Hence, by assumption (2),
\[ [Q_1] \circ_B [P_1] = \rho_{1,*}[R_1] = \rho_{2,*}\varphi_*[R_1]  = \rho_{2,*}[R_2] = [Q_2]\circ_B [P_2].\] 
\end{proof}

\begin{lem}\label{lem: scalar multiple}
    Let $B$ be separated. Let $X$ be a smooth irreducible proper scheme of dimension $d$, equipped with a morphism to $B$. Denote the natural inclusion and the relative diagonal by
    \[i: X\times_B X\hookrightarrow X\times X, \quad \delta_B: X\hookrightarrow X\times_B X\]
    If $\Theta \in \CH_d(X\times_BX)$ satisfies $\Theta|_ {(X\times_B X)\setminus \delta_B(X)}=0$, then there exists $c \in \Q$ such that  $\Theta = c\left[ \Delta_{X/B}\right]$ in $\CH_d(X\times_B X)$. 
\end{lem}
\begin{proof}
    There is an exact sequence \cite[Proposition 1.8]{fulton}:
    \[ \CH_d(X) \xrightarrow{\delta_{B,*}} \CH_d( X\times_B X) \to \CH_d((X\times_B X) \setminus \delta_ B(X))\to 0.\]
    Then the vanishing guarantees the existence of a class $a \in \CH_d(X)$ such that $\Theta = \delta_{B, *}a$. Since $X$ is irreducible, $\CH_d(X)= \Q[X]$, so $a= c[X]$. Hence, 
    \[ \Theta = \delta_{B,*}(c[X]) = c\left[\Delta_{X/B}\right].\]
\end{proof}

\subsection{Relative Chow motives with Lie algebra actions}
Let $\f{g}$ be a split semisimple Lie algebra over $\Q$ with a split Cartan subalgebra $\f{h}$. Fix a choice of simple roots $\a_1,\dots, \a_r$ and denote by $P^+$ the set of dominant integral weights. For each $\lambda\in P^+$, let $V_\lambda$ be the irreducible representation of $\f{g}$ of highest weight $\lambda$. We denote by $V_\lambda[\mu]$ the weight space of weight $\mu$ in $V_\lambda$. For a finite dimensional $\Q$-vector space $V$ and $\BM\in \CHM(B)$, we write $V\otimes_{\Q}\BM$ for the direct sum of $\dim V$ copies of $\BM$ after choosing a basis of $V$. 

Let $\BM\in \CHM(B)$ be a relative Chow motive equipped with a unital algebra homomorphism
    \[ \rho: U(\f{g}) \to \End_{\CHM(B)}(\BM)\]
Throughout this subsection, we assume that $\BM$ admits a finite weight decomposition
\[ \BM = \bigoplus_{\mu\in \Sigma} \BM[\mu], \quad \rho(h)|_{\BM[\mu]} = \mu(h)\Id_{\BM[\mu]} \]
for every $h\in \f{h}$, where $\Sigma\subset \f{h}^*$ is a finite subset. We denote by $\Sigma^+ = \Sigma\cap P^+$. 
\begin{lem}\label{lem:split semisimple}
The image $A= \rho(U(\f{g}))$ is a finite dimensional semisimple algebra. Moreover, for every simple left $A$-module $V$, we have $\End_A(V)=\Q$. 
\end{lem}
\begin{proof}
    For each positive root $\alpha$, choose nonzero root vectors $e_\a\in \f{g}_\a$ and $f_\a\in \f{g}_{-\a}$. Since $\Sigma$ is finite and $\rho(e_\a)$ and $\rho(f_\a)$ shift the weights by $\alpha, -\alpha$ respectively, both operators are nilpotent. Moreover, for every $h\in \f{h}$, we have
    \begin{equation}\label{eq: polynomial}
        \prod_{\mu\in \Sigma}(\rho(h)-\mu(h)\Id_{\BM} ) =0
    \end{equation}
    By the PBW theorem, every element of $A$ is a linear combination of ordered monomials in $\rho(e_\a), \rho(f_\a), \rho(h_i)$ where $\alpha$ runs over the positive roots and $h_1, \dots, h_r$ form a basis of $\f{h}$. The nilpotency and polynomial relations impose bound to the exponents of these monomials. Hence, $A$ is finite dimensional. 

    Since $A$ is a quotient of $U(\f{g})$, every simple left $A$-module is an irreducible $\f{g}$-representation. Treating $A$ (with its left multiplication) as a $\f{g}$-representation, its $\f{g}$-subrepresentations are precisely its left ideals. Since $A$ is finite dimensional, Weyl's complete reducibility theorem yields a decomposition of $A$ into a direct sum of simple left ideals. Hence, $A$ is semisimple. 

    Let $V$ be a simple left $A$-module, hence an irreducible $\f{g}$-representation. Since $\f{g}$ is split semisimple, we have 
    \[ \End_A(V) = \End_{\f{g}}(V) = \Q\]
    by \cite[Corollary 9.4]{milneLAG}. 
\end{proof}

\begin{prop}\label{prop:equivariant decomposition}
    There is a $\f{g}$-equivariant decomposition 
    \[ \BM \cong \bigoplus_{\lambda\in \Sigma^+}V_\lambda \otimes_{\Q}\BW_{\lambda} \]
    where $\f{g}$ acts on each summand through the first factor. 
\end{prop}
\begin{proof}
    The strategy to construct the $\f{g}$-equivariant decomposition of $\BM$ is by suitably decomposing the identity in $A$. Since $\CHM(B)$ is pseudo-abelian and $1_A = \Id_{\BM}$, any decomposition of $1_A$ into a sum of mutually orthogonal idempotents induces a direct sum decomposition of $\BM$. 

    Let $\Lambda$ denote the set of highest weights of the irreducible representations of $A$, viewed as a $\f{g}$-representation via left multiplication. We first check that $\Lambda\subset \Sigma^+$. Note that for every $h\in \f{h}$, we have 
    \[ \prod_{\mu\in \Sigma} (\rho(h)- \mu(h)1_A)=0 \]
    For each $\lambda\in \Lambda$, applying this identity to a highest weight vector of $V_\lambda$ yields 
    \[ \prod_{\mu\in\Sigma} (\lambda(h)-\mu(h))=0\]
    Since this holds for every $h\in \f{h}$, it follows that $\lambda\in \Sigma$. Indeed, otherwise $\f{h}$ would be a finite union of proper hyperplanes. As $\lambda$ is dominant integral, we conclude that $\lambda\in \Sigma^+$.

    For each $\lambda\in \Lambda$, the $\f g$-action on $V_\lambda$ factors through $A$, so we have an algebra homomorphism $\pi_\lambda: A\to \End_{\Q}(V_\lambda)$. Let $\m E_\lambda: = \End_A(V_\lambda)$. By definition, the homomorphism factors through $\End_{\m E_{\lambda}}(V_\lambda)$. Since $A$ is semisimple, the Artin-Wedderburn theorem implies that the algebra homomorphism 
    \[ A\xrightarrow{\sim} \prod_{\lambda\in \Lambda}\End_{ \m E_\lambda}(V_\lambda), \quad a\mapsto (\pi_{\lambda}(a))_{\lambda\in \Lambda} \]
    is an isomorphism. Moreover, Lemma~\ref{lem:split semisimple} guarantees that $\m E_\lambda = \Q$ for every $\lambda\in \Lambda$. Hence, we get 
    \[ A\cong  \prod_{\lambda\in \Lambda} \End_{\Q}(V_\lambda)\]
    Under this identification, the identity of $A$ admits a decomposition 
    \[ 1_A = \sum_{\lambda\in \Lambda} z_\lambda, \quad z_\lambda = (0,\dots, 0, \Id_{V_\lambda}, 0, \dots, 0) \]   
    into mutually orthogonal idempotents. Since $\CHM(B)$ is pseudo-abelian, this induces a direct sum decomposition 
    \[ \BM \cong \bigoplus_{\lambda\in \Lambda}\BM^{(\lambda)}, \quad \BM^{(\lambda)} = \Im(z_\lambda) \]
    Since $z_\lambda$ is central in $A$, the decomposition is $\f{g}$-equivariant. 
    
    Fix $\lambda\in \Lambda$ and choose a weight basis $v_1,\dots, v_d$ of $V_\lambda$, with $v_1$ being a highest weight vector. Let $E_{ij}\in A$ denote the corresponding matrix unit in $\End_{\Q}(V_\lambda)$, with zero on the remaining factors. Let 
    \[ \BW_\lambda = \Im(E_{11}).\]
    Note that evaluation at $v_1$ is an isomorphism of left $A$-modules
    \[ AE_{11}\xrightarrow{\sim} V_\lambda, \quad E_{i1}\mapsto v_i. \]
    Observe that every $a\in AE_{11}$ satisfies 
    \[ a= z_\lambda aE_{11}\in A \]
    and hence defines a morphism $a:\BW_{\lambda} \to \BM^{(\lambda)}.$ This induces an $A$-equivariant evaluation morphism 
    \[ \ev: AE_{11}\otimes_{\Q}\BW_\lambda \to \BM^{(\lambda)} \] 
    With respect to the basis $E_{11}, E_{21}, \dots, E_{d1}$ of $AE_{11}$, this morphism and its inverse can be written explicitly as 
    \[ \mathrm{ev} = \begin{pmatrix}
        E_{11}&E_{21}&\cdots &E_{d1}
    \end{pmatrix}, \quad \mathrm{ev}^{-1} = \begin{pmatrix} E_{11}\\E_{12}\\\vdots \\ E_{1d}\end{pmatrix} \]
    Here $\mathrm{ev}^{-1}$ is well defined because $E_{1i} = E_{11} E_{1i}z_{\lambda}$ so that each $E_{1i}$ defines a morphism from $\BM^{(\lambda)}$ to $\BW_{\lambda}$.

    Therefore, we have the $\f{g}$-equivariant isomorphisms
    \[ V_\lambda \otimes_{\Q}\BW_\lambda \xrightarrow{\sim} AE_{11}\otimes_{\Q}\BW_\lambda \xrightarrow{\sim} \BM^{(\lambda)}.\]
    Taking the direct sum over $\lambda\in \Lambda$ and setting $\BW_{\lambda}=0$ for every $\lambda\in \Sigma^+\setminus \Lambda$ yields the desired decomposition. 
\end{proof}

\begin{rem}
Proposition~\ref{prop:equivariant decomposition} is useful because it allows us to apply results from finite dimensional representation theory to relative Chow motives equipped with a $\f{g}$-action.

The proof combines ideas from \cite{Moonen} and \cite{Negut-Oberdieck-Yin}. The construction of the isotypic projectors follows the strategy of \cite[Claim 3.3]{Negut-Oberdieck-Yin} for absolute motives. The further decomposition of each isotypic summand is inspired by Moonen's construction of the core of a Lefschetz component for the relative Chow motive of abelian  schemes \cite[Theorem 6.5]{Moonen}. In Moonen's setting, the tensor product is taken over the division algebra $\End_{\f{g}}(V)$ which may not be $\Q$. In our setting, the splitness of $\f{g}$ ensures that this algebra is $\Q$. 
\end{rem}  

\begin{cor}\label{cor:highest weight motives}
For every $\lambda\in \Sigma^+$, the inclusion $\BW_\lambda \hookrightarrow \BM[\lambda]$ is the kernel of the morphism
\[ (\rho(e_i))_{i=1}^r: \BM[\lambda] \to \bigoplus_{i=1}^r \BM[\lambda+ \alpha_i] \]
\end{cor}
\begin{proof}
    By Proposition~\ref{prop:equivariant decomposition}, we have 
    \[ \BM[\lambda] \cong \bigoplus_{\mu\in \Sigma^+} V_\mu[\lambda] \otimes_{\Q}\BW_{\mu}. \]
Since $\f{g}$ acts on each isotypic summand through the first factor and an irreducible representation admits a unique highest weight vector up to scalar, we have 
\[ \ker \left( (\rho(e_i))_{i=1}^r\right)\cong \bigoplus_{\mu\in \Sigma^+} \left( \bigcap_{i=1}^r \ker(e_i|_{V_\mu[\lambda]})\right) \otimes_\Q \BW_\mu \cong V_\lambda[\lambda] \otimes_{\Q}\BW_\lambda\cong \BW_\lambda. \]
\end{proof}

\begin{rem}\label{rem: kernel}
In a pseudo-abelian category, arbitrary kernels need not exist. Even when they do, they need not be preserved by additive functors. The proof of Corollary~\ref{cor:highest weight motives} relies on the fact that $\f{g}$ acts on each isotypic summand $V_\mu\otimes_\Q \BW_{\mu}$ through the vector space factor. This reduces the existence of the kernel to the category of finite dimensional vector spaces, where every short exact sequence splits. In particular, the kernel in Corollary~\ref{cor:highest weight motives} is preserved by every additive functor.
\end{rem}

\begin{cor}\label{cor:translation action}
    Let $\alpha\in \Phi$ be a root and choose a nonzero root vector $ x_\alpha\in \f{g}_\a$. For every $\mu\in \Sigma$ and $n>0$, the morphism 
    \[ \rho(x_\a)^n: \BM[\mu] \to \BM[\mu+n\alpha] \]
    is split injective if $\langle \mu, \a^\vee\rangle \leq -n$ and split surjective if $\langle \mu, \a^\vee\rangle \geq -n$. In particular, we have 
    \[ \BM[\mu]\cong \BM[w\mu]\]  
    for every $w\in W$. 
\end{cor}
\begin{proof}
    By Proposition~\ref{prop:equivariant decomposition}, it suffices to consider the linear maps
    \[ \rho(x_\alpha)^n: V_\lambda[\mu]\to V_\lambda[\mu+n\alpha] \]
    Then the claim follows from standard $\f{sl}_2$-representation theory associated with the root $\alpha$. Taking $n=-\langle \mu, \a^\vee\rangle$ whenever it is positive gives an isomorphism between the weight spaces of $\mu$ and its reflection $s_\alpha(\mu)$. Since $W$ is generated by simple reflections, the last assertion follows immediately. 
\end{proof}

\begin{cor}
The Weyl group $W$ acts naturally on the submotive $\BM[0]$. 
\end{cor} 
\begin{proof}
    Recall that each finite dimensional $\f{g}$-representation $V$ integrates to a representation of the associated simply connected group $G$. Hence $W=N_G(T)/T$ acts naturally on $V^T$ \cite[II, \textsection~4]{milneLAG}. In our case, the $T$-invariant part is $V[0]$, so it yields a $W$-action on $\BM[0]$ by Proposition~\ref{prop:equivariant decomposition}.
\end{proof}

\section{Relative Chow motives of Beauville--Mukai systems}
\subsection{Coherent system correspondences}

Recall from Section 2 that, for $\delta= \gamma-C_i$, the coherent system $\f{P}_{\gamma, \delta}$ admits a closed embedding $\f{P}_{\gamma, \delta}\hookrightarrow M_{\gamma}\times_B M_{\delta}$ which defines the relative correspondence class: 
\[ \left[ \f{P}_{\gamma, \delta}\right] \in  \Corr^{(d_{\delta} -d_{\gamma})/2}_B(M_{\gamma}, M_{\delta})\]
To fix the signs of the operators, choose an orientation $\Omega$ of the Dynkin diagram $\mathscr{D}$. Define the matrix $L_\Omega$ by 
\[ (L_\Omega)_{ij} = \begin{cases}
    1,& i=j\\
    -1,& i\to j\textrm{ in }\Omega\\
    0, &\textrm{otherwise}
\end{cases} \]
so that $L_{\Omega} + L_{\Omega}^t = A_{\mathscr{D}}$, where $A_{\mathscr{D}}$ is the Cartan matrix. For $\gamma = \sum_i k_i(\gamma) C_i$, recall the column vector $\underline{k}(\gamma) = (k_1(\gamma), \dots, k_r(\gamma))^t$ and set 
\[ a(\gamma) := L_\Omega \underline{k}(\gamma), \quad b(\gamma) := L_\Omega^t\underline{k}(\gamma)\]
and let $a_i(\gamma)$ and $b_i(\gamma)$ denote their $i$-th components. We collect the identities that will be required later and can be deduced easily 
\begin{align}
    a_i(\gamma+C_i)+b_i(\gamma)&= 1 -C_i\cdot D_\gamma\label{eq: identity1}\\
    a_i(\gamma +C_j) - a_i(\gamma) &= (L_\Omega)_{ij}\label{eq: identity2}\\
    b_j(\gamma-C_i) - b_j(\gamma) &= -(L_{\Omega})_{ij}\label{eq: identity3}\\
    a_i(\gamma+C_j) + b_j(\gamma) &\equiv a_i(\gamma) + b_j(\gamma-C_i)\quad (\textrm{mod } 2)\label{eq: identity4}
\end{align}
for any $i, j\in I$. Here the identity~\eqref{eq: identity4} is deduced from \eqref{eq: identity2} and \eqref{eq: identity3}.

For $i \in I$, define 
\[\Be_i, \Bf_i \in \End_{\CHM(B)}(\bb{M}_\Gamma)\]
as the unique endomorphisms characterized on each summand by 
\begin{align*}
    \Be_{i}|_{\bb{M}_\gamma}&:= (-1)^{a_i(\gamma)} \left[ \f{P}_{\gamma, \delta}\right]: \BM_\gamma \to \BM_{\delta}, \\
 \Bf_{i}|_{\bb{M}_\delta}&:= (-1)^{b_i(\delta)} \left[{}^t \f{P}_{\gamma, \delta}\right]:  \BM_{\delta} \to \BM_\gamma
\end{align*}
Here the restriction is understood to be zero when the target summand does not belong to $\bb{M}_\Gamma$. Define also the operator $\Bh_i\in \End_{\CHM(B)}(\bb{M}_\Gamma)$ by  
\[ \Bh_i|_{\BM_\gamma}:= (C_i\cdot D_\gamma)[\Delta_{M_\gamma/B}] = (C_i\cdot D_\gamma)\Id_{\BM_\gamma}: \BM_\gamma\to \BM_\gamma\]

\subsection{Lie algebra action}
Let $\f{g}$ be the split semisimple Lie algebra over $\Q$ of type $\mathscr{D}$, with Chevalley generators $e_i, f_i, h_i$ for $i\in I$.
\begin{theorem}\label{thm:lie-action}
The endomorphisms $\Be_i, \Bf_i, \Bh_i$ endow $\BM_\Gamma$ with an integrable action of $\f{g}$. Equivalently, the assignment $e_i\mapsto \Be_i, f_i\mapsto \Bf_i, h_i\mapsto \Bh_i$ induces a unital algebra homomorphism 
\[ \rho: U(\f{g}) \to  \End_{\CHM(B)}(\BM_\Gamma). \]
\end{theorem}
Set $[x,y]:= x\circ y - y\circ x$. By the Chevalley--Serre presentation, proving the theorem amounts to verifying the following relations: 
  \begin{enumerate}
    \item $\left[ \Bh_i, \Bh_j\right]= 0$
    \item $\left[ \Bh_i, \Be_j\right] = a_{ij}\Be_j$ and $\left[ \Bh_i, \Bf_j\right] =- a_{ij}\Bf_j$.
    \item $\left[ \Be_i, \Bf_j\right] = 0$ for $i\neq j$. 
    \item $\left[ \Be_i, \Bf_i\right] = \Bh_i$ for $i\in I$. 
    \item (Serre relations) $(\mathrm{ad}\Be_i)^{1-a_{ij}}(\Be_j) =0$ and $(\mathrm{ad}\Bf_i)^{1-a_{ij}}(\Bf_j) =0$ for $i\neq j$. 
  \end{enumerate}

Relations (1), (2), (5) can be deduced formally. We first establish relations (3) and (4) which involve the geometry of the coherent systems. The proof of Theorem~\ref{thm:lie-action} is completed at the end of this subsection.

 Fix $\gamma\in \Gamma$, and set $\gamma' = \gamma- C_i + C_j$. By definition, $\left[\Be_i, \Bf_j\right]|_{\BM_{\gamma}}$ is given by 
\begin{align}
    & \Be_i|_{\BM_{\gamma+C_j}}\circ \Bf_j|_{\BM_{\gamma}} - \Bf_j|_{\BM_{\gamma-C_i}}\circ \Be_i|_{\BM_\gamma}\\
    &= (-1)^{a_i(\gamma+C_j) + b_j(\gamma)}  \left[ \fP_{\gamma+C_j, \gamma'}\right] \circ_B \left[ {}^t \fP_{\gamma+C_j,\gamma}\right] - (-1)^{a_i(\gamma)+b_j(\gamma-C_i)} \left[{}^t \fP_{\gamma', \gamma-C_i}\right]\circ_B \left[ \fP_{\gamma, \gamma-C_i}\right]\\
    &= (-1)^{a_i(\gamma+C_j) + b_j(\gamma)}  \left(\left[ \fP_{\gamma+C_j, \gamma'}\right] \circ_B \left[ {}^t \fP_{\gamma+C_j,\gamma}\right] -  \left[{}^t \fP_{\gamma', \gamma-C_i}\right]\circ_B \left[ \fP_{\gamma, \gamma-C_i}\right]\right)\label{exp: grouped signs}
\end{align}
where the last equality follows from the identity \eqref{eq: identity4}.
In order to study the composition of correspondences, we first consider the following fiber products:
\begin{align*}
    Z_{ij}^+(\gamma)&:= {}^t \fP_{\gamma+C_j,\gamma}  \times_{ M_{\gamma+C_j}}\fP_{\gamma+C_j, \gamma'}\\
    Z_{ij}^-(\gamma)&:= \fP_{\gamma,\gamma-C_i}\times_{M_{\gamma-C_i}} {}^t\fP_{\gamma',\gamma-C_i}.
\end{align*}
Let 
\[  \rho_{ij, \gamma}^{\pm}: Z_{ij}^{\pm}(\gamma) \to M_{\gamma}\times_B M_{\gamma'}\]
be the natural projections to the endpoints. 

When $i=j$, we have $\gamma'=\gamma$. Let
\[ X_\gamma^\circ := (\mgamma\times_B \mgamma)
\setminus \Delta_{\mgamma/B} \]
be the complement of the relative diagonal. We set
\[ Z_{ii}^{\pm,\circ}(\gamma)
:= (\rho_{ii,\gamma}^{\pm})^{-1}(X_\gamma^\circ) \]
and denote the restricted projections by
\[ \rho_{ii,\gamma}^{\pm,\circ}:
Z_{ii}^{\pm,\circ}(\gamma)\to X_\gamma^\circ. \]

A point $z\in Z_{ij}^+(\gamma)$ is represented by $z= (( G_+, U_1), (G_+, U_2))$ where 
    $G_+ \in M_{\gamma+C_j}$ and $U_1 \subset \Hom(E_j, G_+),  U_2 \subset \Hom(E_i, G_+)$ are one-dimensional subspaces. Equivalently, it is represented by two short exact sequences
    \begin{equation}\label{ses 1}
    \begin{aligned}
    0 \to A_1 \xrightarrow{u_1} G_+\xrightarrow{\pi_1} G_1 \to 0\\
    0 \to A_2 \xrightarrow{u_2} G_+\xrightarrow{\pi_2} G_2 \to 0
    \end{aligned}
    \end{equation}
    where $A_1 = U_1\otimes E_j,A_2 = U_2\otimes E_i$. 
When $i\neq j$, the two subsheaves $A_1, A_2$ are necessarily distinct.
When $i=j$, this is also the case provided that $z$ lies
over the complement of the relative diagonal.

The following lemma shows that whenever $A_1$ and $A_2$
are distinct, we may take the quotient by both subsheaves
simultaneously while preserving stability.

\begin{lem}\label{lem:simultaneous quotient}
Let $G_+\in M_{\gamma+C_j}$
and suppose that $A_1,A_2\subset G_+$ are subsheaves
such that $  A_1\cong E_j,A_2\cong E_i.$ Assume that $A_1\neq A_2$ when $i=j$. Then the natural
morphism $A_1\oplus A_2\to G_+$ induces a short exact sequence
\[
    0\to A_1\oplus A_2\to G_+
    \xrightarrow{q}G_-\to 0,
\]
where $G_-\in M_{\gamma-C_i}$. Moreover, we have
\[
    \Hom(G_+,G_-)=\C q.
\]
\end{lem}

\begin{proof}
    We first show that $\pi_1u_2\neq 0$. Otherwise, $u_2$ factors through $\ker(\pi_1) = A_1$. When $i\neq j$, this contradicts $\Hom(E_i, E_j)=0$. When $i=j$, since $E_i$ is simple, the induced nonzero morphism $A_2\to A_1$ is an isomorphism, contradicting $A_1\neq A_2$. 
    
    Since $A_2$ is a line bundle on the integral curve $C_i$ and $G_1$ is pure of dimension one, the composition $\pi_1u_2$ is injective. Similarly, $\pi_2u_1$ is injective. In particular, $A_1\cap A_2 = \ker (\pi_1 u_2) =0$, so that the natural morphism 
\[ (u_1,u_2): A_1\oplus A_2 \to G_+\]
is injective. Hence, the quotient
    \[ G_-:= G_+/(A_1\oplus A_2)\]
    sits in the two short exact sequences
    \begin{align*}
        0\to A_2 \xrightarrow{\pi_1 u_2} G_1 \xrightarrow{r_1}G_-\to 0\\
        0\to A_1 \xrightarrow{\pi_2 u_1} G_2 \xrightarrow{r_2}G_-\to 0\\
    \end{align*}
    Again, by Lemma~\ref{lem:second projection}, $G_-\in M_{\gamma-C_i}$.

It remains to show that $\Hom(G_+,G_-)=\C q$.
First, observe that every nonzero morphism
$f:G_+\to G_-$ is surjective by stability (Lemma~\ref{lem: stability}). Consider $f- \lambda q$ for some $\lambda\in \C$. Since $\ker(q)$ is supported on $C_i\cup C_j$, we can choose a closed point $x\in \Supp(G_+)\setminus (C_i\cup C_j)$ such that the restriction of $q|_x$ to the fiber over $x$ is an isomorphism $G_+|_x\xrightarrow{\sim}G_-|_x$. Choose an eigenvalue $\lambda\in\C$ of the endomorphism
$(q|_x)^{-1}f|_x$ of $G_+|_x$. Then
$(f-\lambda q)|_x$ is not surjective. Hence
$f-\lambda q$ cannot be surjective and must therefore
vanish by the preceding observation.
\end{proof}

\begin{prop}\label{prop: isomorphism}
Fix $i, j\in I$. Let $\gamma\in \Gamma$ be such that $\gamma':= \gamma -C_i+ C_j \in \Gamma$. Then 
\begin{enumerate}
    \item If $i\neq j$, there is an isomorphism 
    \[\varphi_{ij,\gamma}: Z_{ij}^+(\gamma)\xrightarrow{\sim} Z_{ij}^{-}(\gamma)\]
    such that
    $\rho^-_{ij, \gamma}\circ \varphi_{ij,\gamma} = \rho^+_{ij,\gamma}.$
    \item If $i=j$, there is an isomorphism 
    \[\varphi_{ii, \gamma}:Z_{ii}^{+, \circ}(\gamma) \xrightarrow{\sim}Z_{ii}^{-, \circ}(\gamma)\]
    such that $\rho^{-, \circ}_{ii, \gamma}\circ \varphi_{ii,\gamma} = \rho^{+,\circ}_{ii,\gamma}$. 
\end{enumerate}
\end{prop}
\begin{proof}
    We treat both cases simultaneously, with the understanding that when $i=j$, we restrict to $Z_{ii}^{\pm,\circ}(\gamma)$. Retain the notation of Lemma~\ref{lem:simultaneous quotient}. For $z\in Z_{ij}^+(\gamma)$, the simultaneous quotient
$G_-:=G_+/(A_1\oplus A_2)$ induces two quotients
\[
    G_1\xrightarrow{r_1}G_-\xleftarrow{r_2}G_2
\]
with $\ker(r_1)\cong E_i$ and $\ker(r_2)\cong E_j$.
These define a point $\varphi_{ij,\gamma}(z)\in Z_{ij}^-(\gamma)$
with the same endpoints $(G_1,G_2)$.
    
    Conversely, start with a point $((G_1,V_1), (G_2,V_2))$ of $Z_{ij}^-(\gamma)$ over $G_-\in M_{\gamma-C_i}$, or equivalently, 
    \begin{equation}\label{ses 2}
    \begin{aligned}
        0\to B_1\to G_1 \xrightarrow{r_1}G_-\to 0\\
        0\to B_2\to  G_2 \xrightarrow{r_2}G_-\to 0
    \end{aligned}
    \end{equation}
    where $B_1 = V_1\otimes E_i$ and $B_2 = V_2\otimes E_j$. Then we define 
    \[ G_+:= \ker(G_1\oplus G_2 \xrightarrow{r_1-r_2}G_-). \]
    Clearly, the two projections give short exact sequences
    \begin{equation}\label{ses 3}
    \begin{aligned}
        0\to B_2 \to G_+ \xrightarrow{\pi_1} G_1\to 0\\
        0\to B_1 \to G_+ \xrightarrow{\pi_2} G_2\to 0
    \end{aligned}
    \end{equation}
    We need to check that $G_+ $ is stable. Since $G_1, G_2$ are stable and $G_1\not \cong G_2$, at least one of $\Hom(G_1, G_2)$ and $\Hom(G_2, G_1)$ vanishes. If both sequences in \eqref{ses 3} split, their sections $s_1,s_2$ would induce nonzero maps $\pi_2s_1:G_1\to G_2$ and $\pi_1s_2:G_2\to G_1$. Indeed, by $r_1\pi_1= r_2\pi_2$, $(r_2\pi_2)s_1 = (r_1\pi_1)s_1 = r_1\neq 0$ and similarly for $(r_1\pi_1)s_2 = (r_2\pi_2)s_2 = r_2\neq 0$. Hence, at least one of the sequences is non-split. Applying Lemma~\ref{lem:second projection} to that non-split sequence shows that $G_+$ is stable and $G_+\in M_{\gamma+C_j}$. Then the induced one-dimensional subspaces in \eqref{ses 3} define a point in $Z_{ij}^+(\gamma)$. 

    The two constructions are inverse by the following canonical identifications. Starting with $G_+$ with the pair of sequences \eqref{ses 1}, the condition $A_1\cap A_2=0$ gives an isomorphism
    \[ \theta :=(\pi_1, \pi_2): G_+ \xrightarrow{\sim} \ker \left(G_1\oplus G_2 \xrightarrow{r_1-r_2}G_-\right).\]
    Since $\theta u_1 = (0,\pi_2u_1)$ and $\theta u_2 = (\pi_1u_2,0)$, the isomorphism identifies the reconstructed $B_2, B_1$ with the original $A_1,A_2$ respectively. Conversely, starting with $G_-$ with the pair of sequences \eqref{ses 2}, the common composition $r_1\pi_1 = r_2\pi_2$ induces an isomorphism 
    \[\ker \left(G_1\oplus G_2 \xrightarrow{r_1-r_2}G_-\right) /(B_1\oplus B_2)\xrightarrow{\sim}G_-\]
    This isomorphism commutes with the natural maps from $G_1$ and $G_2$, so it recovers $r_1, r_2$ and the original $B_1,B_2$. 

    Finally, both constructions commute with base change and are independent of the choice of local universal families up to isomorphism, hence descend to mutually inverse morphisms.
\end{proof}

We recall the description of the differential of the first projection $p_{\gamma}: \f{P}_{\gamma, \delta}\to M_{\gamma}$ following \cite[Section 1.4]{yoshioka}. In our setting, it admits an elementary proof using first order deformations of sheaves. 

    \begin{lem}\label{lem:differential}
        Let $(F, U) \in \f{P}_{\gamma, \delta}$ and $u: U\otimes E_i\hookrightarrow F$ be the evaluation map. Under the identification $T_FM_\gamma\cong \Ext^1(F, F)$, the differential of $p_{\gamma}$ satisfies 
        \[ \Im( dp_{\gamma}|_{(F, U)}) = \ker (\Ext^1(F, F) \xrightarrow{u^*}\Ext^1(U\otimes E_i, F)) \]
    \end{lem}

\begin{proof}
    Let $A = U\otimes E_i$. Let $\xi\in \Ext^1(F, F)$ be represented by 
    \[ 0 \to F \to \m F_\xi \to F \to 0 \]
    Then $\xi$ lies in the image $\Im( dp_{\gamma}|_{(F, U)})$ if and only if $u$ lifts to a map $\tilde{u}:A\to \m F_\xi$. 
    Applying $\Hom(F, -)$ and $\Hom(A, -)$ to the sequence above, we get the following commutative diagram with exact rows: 
    \begin{equation}
        \begin{tikzcd}
            \Hom(F, \m F_\xi)\arrow[d,"u^*"] \arrow[r]&\Hom(F, F)\arrow[d,"u^*"] \arrow[r, "\partial_F"]&\Ext^1(F, F) \arrow[d,"u^*"]\\
            \Hom(A, \m F_\xi) \arrow[r]&\Hom(A, F) \arrow[r, "\partial_A"]&\Ext^1(A, F) 
        \end{tikzcd}
    \end{equation}
    Since $\partial_F(\Id_F)= \xi$, we have $\partial_A(u)  = \partial_A(u^*\Id_F) =  u^*\xi$ by the commutativity of the diagram. Thus $u$ admits a lift to $\tilde{u}:A\to \m F_\xi$ if and only if $u^*\xi=0$, as desired. 
\end{proof}

\begin{prop}\label{prop: smoothness}
Fix $i, j\in I$. Let $\gamma\in \Gamma$ be such that $\gamma':= \gamma -C_i+ C_j \in \Gamma$. Then: 
\begin{enumerate}
    \item If $i\neq j$, both $Z_{ij}^+(\gamma)$ and $Z_{ij}^-(\gamma)$ are smooth of pure dimension $(d_\gamma+ d_{\gamma'})/2$. 
    \item If $i=j$, both $Z_{ii}^{+,\circ}(\gamma)$ and $Z_{ii}^{-,\circ}(\gamma)$ are smooth of pure dimension $d_\gamma$. 
\end{enumerate}

\end{prop}

\begin{proof}
We treat both cases simultaneously, with the understanding that when $i=j$, we restrict to $Z_{ii}^{\pm,\circ}(\gamma)$. By Proposition~\ref{prop: isomorphism}, it suffices to prove the assertion for $Z^+_{ij}(\gamma)$. 

For simplicity, we write \[ P := {}^t \fP_{\gamma+C_j,\gamma}, \quad Q: =\fP_{\gamma+C_j, \gamma'}, \quad Y:= M_{\gamma+C_j} \]
so that $Z^+_{ij}(\gamma) = P\times_YQ$. 
Let $f: P\to Y$ and $g:Q\to Y$ be the natural projections. Let $z=(x_1,x_2)\in Z_{ij}^+(\gamma)$ be represented by
the two short exact sequences in \eqref{ses 1}.
We shall show that the two projections are transverse at $z$.

By Lemma~\ref{lem:simultaneous quotient}, we have a short exact sequence 
\[0\to A_1\oplus A_2 \xrightarrow{(u_1,u_2)} G_+ \xrightarrow{q}G_-\to 0 \]
Applying $\Hom(-, G_+)$ yields the sequence
\[ \Ext^1(G_+, G_+) \xrightarrow{(u_1^*,u_2^*)} \Ext^1(A_1\oplus A_2, G_+) \to \Ext^2(G_-, G_+) \xrightarrow{q^*} \Ext^2(G_+,G_+).\]
The last map $q^*$ is dual to 
\[ \Hom(G_+, G_+)\to \Hom (G_+, G_-), \quad h\mapsto q\circ h\]
by Serre duality. Note that $\Hom(G_+, G_+)=\C \Id$ by stability of $G_+$ and $\Hom(G_+,G_-)= \C q$ by Lemma~\ref{lem:simultaneous quotient}. The map above is an isomorphism and so $(u_1^*, u_2^*)$ is surjective. Then an elementary linear algebra argument shows that 
\[ \Ext^1(G_+, G_+)  = \ker (u_1^*)+\ker (u_2^*). \]
On the other hand, by Lemma~\ref{lem:differential}, we have 
\[ \ker (u_1^*) = \Im(df_{x_1}), \quad \ker (u_2^*) = \Im(dg_{x_2}). \]
Hence, we conclude that 
\[ \Im(df_{x_1}) + \Im(dg_{x_2}) = \Ext^1(G_+,G_+) = T_{G_+}Y \]
which means that $f$ and $g$ are transverse at $z$. This yields the short exact sequence
    \[ 0 \to T_zZ^+_{ij}(\gamma)\to T_{x_1}P\oplus T_{x_2}Q\to T_{G_+}Y\to 0 \]
    It follows that the tangent space of $Z_{ij}^+(\gamma)$ has the expected dimension: 
    \[ \dim T_{z} Z^{+}_{ij}(\gamma) = \dim P + \dim Q- \dim Y = \frac{d_\gamma+ d_{\gamma'}}{2} \]
    Note that the scheme $Z_{ij}^+(\gamma)$, as a fiber product, is obtained by pullback $(f, g):P\times Q\to Y\times Y$ along the diagonal $\Delta_{Y}:Y\to  Y\times Y$. Since $Y$ is smooth, the diagonal is a regular embedding of codimension $\dim Y$, so the fiber product is locally defined by at most $d_{\gamma+C_j}$ equations in $P\times Q$ which yields 
    \[\dim \O_{Z^+_{ij}(\gamma), z}\geq \dim P+ \dim Q -\dim Y =\frac{d_\gamma+d_{\gamma'}}{2}.  \]
    Combining the inequality with the usual bound yields: 
    \[ \frac{d_\gamma+ d_{\gamma'}}{2} \leq \dim \O_{Z^+_{ij}(\gamma), z} \leq \dim T_z Z^+_{ij}(\gamma)\leq \frac{d_\gamma+ d_{\gamma'}}{2}\] 
    Therefore, $Z^+_{ij}(\gamma)$ is smooth of dimension $\frac{d_\gamma+ d_{\gamma'}}{2}$.
\end{proof}

\begin{prop}\label{prop:off-diagonal-commutator}
For $i\neq j$, $\left[ \Be_i, \Bf_j\right] = 0$. 
\end{prop}
\begin{proof}
Using the expression of $\left[ \Be_i, \Bf_j\right]$ in the form of \eqref{exp: grouped signs}, it suffices to show that 
\[\left[ \fP_{\gamma+C_j, \gamma'}\right] \circ_B \left[ {}^t \fP_{\gamma+C_j,\gamma}\right] =  \left[{}^t \fP_{\gamma', \gamma-C_i}\right]\circ_B \left[ \fP_{\gamma, \gamma-C_i}\right]\]
This follows from Lemma~\ref{lem: commutativity} whose hypotheses are satisfied by Proposition~\ref{prop: smoothness} and Proposition~\ref{prop: isomorphism}.
\end{proof}
\begin{prop}\label{prop:diagonal-commutator}
For $i\in I$, $\left[ \Be_i, \Bf_i\right] = \Bh_i$.     
\end{prop}
\begin{proof}
    Fix $i$ and $\gamma\in \Gamma$. Let $m=C_i\cdot D_\gamma$ and 
    \[ \Theta_{i, \gamma}: = \left[ \Be_i, \Bf_i\right] |_{\BM_\gamma} = (-1)^{1-m}  \left(\left[ \fP_{\gamma+C_i, \gamma}\right] \circ_B \left[ {}^t \fP_{\gamma+C_i,\gamma}\right] -  \left[{}^t \fP_{\gamma, \gamma-C_i}\right]\circ_B \left[ \fP_{\gamma, \gamma-C_i}\right]\right)\]
    where the last equality follows from identity~\eqref{eq: identity1} and the expression~\ref{exp: grouped signs}. 
    Retain the notation $\rho_{ii, \gamma}^{\pm, \circ}:Z_{ii}^{\pm,\circ}(\gamma)\to X_\gamma^\circ$ introduced above. By applying the argument of Lemma~\ref{lem: commutativity} over $X_\gamma^\circ$, Proposition~\ref{prop: smoothness}(2) and Proposition~\ref{prop: isomorphism}(2) imply that 
    \[ \Theta_{i, \gamma}|_{X_\gamma^\circ}=0\]
    Since $M_\gamma$ is irreducible, Lemma~\ref{lem: scalar multiple} yields $\Theta_{i, \gamma} = c_{i,\gamma} \left[ \Delta _{M_{\gamma}/B}\right]$.  It remains to show that $c_{i,\gamma} = m$. 

    The computation of $c_{i,\gamma}$ can be carried out by passing to the absolute case. Indeed, let $i: M_{\gamma}\times_B M_{\gamma}\to M_{\gamma}\times \mgamma$, by Lemma~\ref{lem:rel-to-abs}, we have 
    \[ i_*\Theta_{i,\gamma} = (-1)^{1-m}  \left(\left[ \fP_{\gamma+C_i, \gamma}\right] \circ \left[ {}^t \fP_{\gamma+C_i,\gamma}\right] -  \left[{}^t \fP_{\gamma, \gamma-C_i}\right]\circ \left[ \fP_{\gamma, \gamma-C_i}\right]\right) = c_{i,\gamma}\left[\Delta_{M_{\gamma}} \right]\]
    which is reduced to the absolute case. By restricting to the Brill-Noether locus and the same excess intersection computation as in \cite[(2.28)-(2.44)]{yoshioka}, we deduce that $c_{i,\gamma}=m$. 

\end{proof}

\begin{proof}[Proof of Theorem~\ref{thm:lie-action}]
  
Relations (1) and (2) are obvious. On $\BM_{\gamma}$, both $\Bh_i$ and $\Bh_j$ act by scalars, hence $[\Bh_i, \Bh_j]=0$. For $(2)$, we have 
\[  \left[ \Bh_i, \Be_j\right]|_{\BM_\gamma}= (C_i\cdot D_{\gamma-C_j} - C_i \cdot D_{\gamma})\Be_j|_{\BM_\gamma}  = -C_i\cdot C_j \Be_j|_{\BM_\gamma} = a_{ij}\Be_j|_{\BM_\gamma} \] 
The same argument works for $\Bf_j$. Relations (3) and (4) are established in Proposition~\ref{prop:off-diagonal-commutator} and Proposition~\ref{prop:diagonal-commutator}. Fix distinct $i, j\in I$ and consider the vector space
\[ L_{ij} := \textrm{span}_{\Q}\{ (\mathrm{ad}\Be_i)^{k}(\Be_j)\mid k\geq 0  \} \subset \End_{\CHM(B)}(\BM_\Gamma) . \]
By relations (2)-(4), the adjoint action of $\Be_i, \Bf_i, \Bh_i$ defines an $\f{sl}_2$-action on $L_{ij}$. 
Since $\Gamma$ is finite and $\Be_i,\Bf_i$ shift the summand by $-C_i, +C_i$, these operators are nilpotent. In particular, $\mathrm{ad}\Be_i$ is nilpotent and $L_{ij}$ is in fact a finite dimensional $\f{sl}_2$-module. Moreover, relations (2) and (3) give $[\Bh_i,\Be_j]=a_{ij}\Be_j$ and $[\Bf_i, \Be_j]=0$. It follows that $\Be_j$ is a lowest-weight vector of weight $a_{ij}$ in the $\f{sl}_2$-module $L_{ij}$. Then standard $\f{sl}_2$ arguments applied to $L_{ij}$ (see e.g. \cite[\textsection~3.3]{kac}) yield $(\mathrm{ad}\Be_i)^{1-a_{ij}}(\Be_j) =0$. The analogous argument for the span of $(\mathrm{ad}\Bf_i)^{k}(\Bf_j)$ yields the remaining relation.

\end{proof}

\subsection{Highest weight submotives of Beauville-Mukai systems}\label{sec:highest-weight-submotives}
We now apply the isotypical decomposition of the Lie algebra action of $\f{g}$ on $\BM_{\Gamma}$. We identify the simple root $\alpha_i$ of $\f{g}$ with $C_i$, so that 
\[ \langle \gamma, \a_i^\vee\rangle = -\gamma \cdot C_i\]
Recall that 
\[ \Bh_i|_{\BM_\gamma} = (D_\gamma\cdot C_i) \Id_{\BM_{\gamma}} = \langle -\gamma, \a_i^\vee\rangle \Id_{\BM_\gamma} \]
Thus the decomposition 
\[ \BM_{\Gamma} = \bigoplus_{\gamma\in \Gamma}  \BM_{\gamma}\]
is naturally the weight decomposition of $\BM_{\Gamma}$ with $\BM_{\Gamma}[-\gamma] = \BM_{\gamma}$ according to our convention. 
Denote by 
\[\Gamma^+ = \{ \gamma\in \Gamma\mid -\gamma\cdot C_i\geq 0 \quad \textrm{for every } i\} \]
the set of dominant weights in $\Gamma$. By Proposition~\ref{prop:equivariant decomposition}, we also have a $\f{g}$-equivariant decomposition
\[ \BM_{\Gamma} \cong \bigoplus_{\lambda\in \Gamma^+}V_\lambda \otimes_{\Q}\BW_{\lambda}. \]
Taking the summand of weight $-\gamma$ yields
\begin{equation}\label{eq:highest decomposition}
    \BM_{\gamma} \cong \bigoplus_{\lambda\in \Gamma^+} V_\lambda[-\gamma]\otimes_{\Q}\BW_\lambda 
\end{equation}
In particular, for every $\lambda\in \Gamma^+$, we have
\[ \BM_{-\lambda} \cong \BW_{\lambda} \oplus \bigoplus_{\substack{\mu\in \Gamma^+\\\mu>\lambda }}V_\mu[\lambda]\otimes_\Q \BW_\mu\]
where $>$ denotes the dominance order. Here we have used that $V_\mu[\lambda]\neq 0$ implies $\mu\geq\lambda$ and $\dim V_{\lambda}[\lambda]=1$.

In general, a dominant weight of a finite dimensional $\f{g}$-representation need not be the highest weight of an irreducible summand. However, it turns out that every highest weight submotive $\BW_{\lambda}$ is nonzero and coincides with the motive $\BM_{-\lambda}$ on an open subset of $B_{-\lambda}$.
\begin{theorem}\label{thm:support}
    For every $\lambda\in \Gamma^+$, let 
    \[U_{-\lambda} := B_{-\lambda}\setminus \bigcup_{i=1}^r B_{-\lambda -C_i} \]
    where $B_\gamma=\emptyset$ if $\gamma\not\in \Gamma$. Then $U_{-\lambda}$ is a dense open subset of $B_{-\lambda}$ and 
        \[ \BW_{\lambda} |_{U_{-\lambda}} \cong \BM_{-\lambda}|_{U_{-\lambda}} \]
    In particular, $\BW_{\lambda }\neq 0$.     
\end{theorem}
\begin{proof}
    First, we observe that by Proposition~\ref{prop: fibration structure}, for every $i$ such that $-\lambda -C_i\in \Gamma$, we have 
    \[ \dim B_{-\lambda- C_i} = \dim B_{-\lambda} + \lambda \cdot C_i -1 = \dim B_{-\lambda} -\langle \lambda, \a_i^\vee\rangle -1< \dim B_{-\lambda} \]
    where the last inequality follows because $\lambda$ is dominant. Hence, $U_{-\lambda}$ is actually a dense open subset of $B_{-\lambda}$. 

    Now let $U := B\setminus \bigcup_{i=1}^r B_{-\lambda -C_i}$ so that $U_{-\lambda} = U\cap B_{-\lambda}$. By construction, $\BM_{-\lambda -C_i}|_U=0$ for every $i$. Thus the raising operators 
    \[ \Be_i|_U: \BM_{-\lambda}|_U\to \BM_{-\lambda - C_i}|_U\]
    vanish. Applying Corollary~\ref{cor:highest weight motives} and restricting to $U$ yields
    \[ \BW_{\lambda}|_U \cong \BM_{-\lambda}|_U \]
    Since both sides are supported on $U_{-\lambda}$, this gives the desired isomorphism. 

    Finally, $\BM_{-\lambda}|_{U_{-\lambda}}\neq 0$ since its cohomological realization has nonzero stalks at every point of $U_{-\lambda}$. Hence $\BW_{\lambda}\neq 0$. 
\end{proof}

We conclude this subsection with a consequence for the supports of the BBDG decomposition theorem. 
\begin{cor}\label{cor:direct summand}
For every $\lambda\in \Gamma^+$, the relative Chow motive $\BM_{-\lambda}$ is isomorphic to a direct summand of $\BM_0$. Hence, every support appearing in the BBDG decomposition of $R\overline{h}_{-\lambda,*}\Q_{M_{-\lambda}}$ also occurs in that of $R\overline{h}_{0, *}\Q_{M_0}$. In particular, \(B_\gamma\) occurs as a support in the BBDG decomposition for \(\overline h_0\) for every \(\gamma\in\Gamma\).
\end{cor}
\begin{proof}
Write $\lambda$ as a sum of simple roots. By negative definiteness, whenever $\lambda\neq 0$, there exists a simple root $C_i$ occurring in this sum such that $\lambda\cdot C_i<0$. Then Corollary~\ref{cor:translation action} yields a split injection $\Bf_i: \BM_{-\lambda} \hookrightarrow \BM_{-\lambda+C_i}$. Repeating this argument gives the desired split injection to $\BM_0$. Applying the realization functor yields the second part. 

\end{proof}
\begin{rem}\label{label:direct summand}
By Weyl symmetry, the preceding corollary extends to every $\gamma\in \Gamma$. Indeed, there exists a unique $\lambda\in \Gamma^+$ such that $-\lambda\in W\gamma$, then Corollary~\ref{cor:translation action} yields an isomorphism $\BM_{\gamma}\cong \BM_{-\lambda}$. Hence, $\BM_\gamma$ is isomorphic to a direct summand of $\BM_0$. 
\end{rem}

Denote by $K_\lambda=\Real_B(\BW_\lambda)$ for
$\lambda\in\Gamma^+$. The constant sheaf on $B_{-\lambda}$ will be regarded as a sheaf on $B$ via the closed embedding.
\begin{lem}\label{lem:constant-summand}
The complex $K_\lambda$ is supported on $B_{-\lambda}$ and contains
$\Q_{B_{-\lambda}}$ as a direct summand in $\mathrm D^b_c(B,\Q)$.
\end{lem}
\begin{proof}
    As a direct summand of $R\overline{h}_{-\lambda, *}\Q[d_{-\lambda}]$, the complex $K_\lambda$ is supported on $B_{-\lambda}$ and is a direct sum of shifts of simple perverse sheaves by the BBDG decomposition theorem. Shrinking $U_{-\lambda}$ if necessary, we may assume that $\overline{h}_{-\lambda}$ is smooth over $U_{-\lambda}$. By Theorem~\ref{thm:support}, we have 
    \[{}^p\m H^{n_{-\lambda}}(K_\lambda)|_{U_{-\lambda}}\cong  \m H^0(K_{\lambda})|_{U_{-\lambda}}[n_{-\lambda}]\cong R^{d_{-\lambda}}\overline{h}_{-\lambda, *}\Q|_{U_{-\lambda}}[n_{-\lambda}]\cong \Q|_{U_{-\lambda}}[n_{-\lambda}] \]
    where the last isomorphism follows from the connectedness of the fibers (Proposition~\ref{prop: fibration structure}). Hence, by semisimplicity, $\mathrm{IC}_{B_{-\lambda}}(\Q)$ is a direct summand of ${}^p\m H^{n_{-\lambda}}(K_\lambda)$. Since $B_{-\lambda}$ is smooth, it follows that 
    \[ \mathrm{IC}_{B_{-\lambda}}(\Q)[-n_{-\lambda}]\cong \Q_{B_{-\lambda}} \]
    is a direct summand of $K_{\lambda}$. 
\end{proof}

\begin{theorem}\label{thm:top-summand}
For every $\gamma\in\Gamma$, the sheaf $R^{d_\gamma}\overline h_{\gamma,*}
\Q_{M_\gamma}$ contains the direct summand
\[
 \bigoplus_{\lambda\in\Gamma^+}
              V_\lambda[-\gamma]\otimes_\Q\Q_{B_{-\lambda}}.
\]
\end{theorem}
\begin{proof}
Applying $\m H^0\circ \Real_B$ to \eqref{eq:highest decomposition}, we obtain
\begin{equation}\label{eq:real-weight}
 R^{d_\gamma}\overline h_{\gamma,*}\Q_{M_\gamma}\cong
 \bigoplus_{\lambda\in\Gamma^+}V_\lambda[-\gamma]\otimes_\Q \m H^0(K_\lambda).
\end{equation}
Then apply Lemma~\ref{lem:constant-summand}.
\end{proof}

\begin{cor}\label{cor:lower-bound}
For every $b\in B$ and $\gamma\in\Gamma$,
\[
 \#\Irr(M_{\gamma,b})\geq
 \sum_{\substack{\lambda\in\Gamma^+\\ b\in B_{-\lambda}}}
            \dim V_\lambda[-\gamma].
\]
\end{cor}
\begin{proof}
Taking the stalk at $b$ and using proper base change, the left hand
side is the dimension of $H^{d_\gamma}(M_{\gamma,b},\Q)$ since
all irreducible components of a nonempty fiber have dimension $n_\gamma$.
The assertion follows from Theorem~\ref{thm:top-summand}.
\end{proof}

\section{Perfect bases and highest weight components}\label{sec:perfect}

\subsection{Cohomology of fibers}
The Lie algebra action in Theorem~\ref{thm:lie-action} induces an action of $\mathfrak{g}$ on 
\[\Real_B(\BM_{\Gamma}) = \bigoplus_{\gamma\in \Gamma}R\overline{h}_{\gamma,*}\Q_{M_\gamma}[d_\gamma] \] 
Let $i_b: b\hookrightarrow B$ be the inclusion. For each $j$, taking $H^j\circ i_b^*$ further induces an action of $\mathfrak{g}$ on 
\[ V_b^j = \bigoplus_{\gamma\in \Gamma}H^{d_\gamma+j}(M_{\gamma, b}, \Q) \]
by proper base change. Each summand $H^{d_\gamma+j}(M_{\gamma, b}, \Q)$ indexed by $\gamma$ has weight $-\gamma$.  We write $e_i$ for the action of $\Be_i$ on cohomology.

For $j=0$, every irreducible component of a nonempty fiber $M_{\gamma, b}$ is Lagrangian and has complex dimension $n_\gamma= d_\gamma/2$ by Proposition~\ref{prop: fibration structure}. So, 
\[ H^{d_\gamma}(M_{\gamma, b}, \Q)\cong H_{d_\gamma}(M_{\gamma, b}, \Q)^\vee \cong \CH_{n_\gamma}(M_{\gamma, b})^\vee \]
Indeed, both top homology and the Chow group of top dimensional
cycles have a basis given by the fundamental classes of the irreducible
components. For each $Z\in\Irr(M_{\gamma,b})$, write $\eta_Z$ for
the corresponding dual class. Thus
$\bm B_b=\{\eta_Z\mid Z\in\m Z_b\}$ is a weight basis of $V_b^0$ i.e. a basis consisting of weight vectors.

\subsection{Perfect bases}
We recall the notion of perfect basis defined by Berenstein--Kazhdan~\cite[Definition 5.30]{Berenstein-Kazhdan}. When applying the results of \cite{Berenstein-Kazhdan}, we extend
scalars to $\C$.

Let $V=\bigoplus_\mu V[\mu]$ be a finite dimensional representation of $\g$ with its weight decomposition.  A basis $\bm{B}$ of $V$ is a weight basis if each $v\in \bm{B}$ lies in a weight space $V[\mu]$, in which case we write $\wt(v)=\mu$. For $i\in I$ and $v\neq 0$, define 
\[ \ell_i(v)= \max\{k\geq 0\mid e_i^kv\neq 0\}\]
\begin{definition}
    A weight basis $\bm{B}$ is perfect if, for each $i\in I$, there is a map $\te_i^{\bm B}: \bm{B}\to \bm{B}\sqcup \{0\}$, injective on the subset where it is nonzero, satisfying the following conditions: for every $v\in \bm{B}$,
    \begin{enumerate}
        \item $\te_i^{\bm B}(v)=0$ if and only if $e_iv=0$, equivalently $\ell_i(v)=0$. 
        \item If $ \ell_i(v)>0$, there is a scalar $c_{i,v}\in \C^\times$ such that 
        \[e_i(v) -c_{i,v}\te_i^{\bm B}(v)\in \ker(e_i^{\ell_i(v)-1})\]
    \end{enumerate}
\end{definition}
Let $\tf_i^{\bm B}$ be the partial inverse of $\te_i^{\bm{B}}$, extended by zero. Let 
\[\ve_i^{\bm B}(v)= \ell_i(v),\quad \vp_i^{\bm B}(v)= \ell_i(v) + \langle \wt(v), \alpha_i^\vee\rangle.\]
By \cite[Claim 5.31]{Berenstein-Kazhdan}, the data $(\bm{B},\wt, \te_i^{\bm B}, \tf_i^{\bm B}, \ve_i^{\bm B}, \vp_i^{\bm B})$ endows the perfect basis $\bm{B}$ with an upper normal crystal structure, which we denote $\m C(V, \bm{B})$. 

We now return to the basis $\bm B_b$ of $V_b^0$. To show that it is perfect, we first study the leading terms of the action of $\Bf_i$ on the fundamental classes of the irreducible components. Fix $i\in I$ and $\gamma,\delta\in\Gamma$ with $\delta=\gamma-C_i$. As explained in Example~\ref{exmp: one-point motive}, by composition with morphisms from $h(\{b\})$, the operators
$\Bf_i$ and $\Be_i$ act on the top dimensional cycles of the fibers.
For $Y\in\Irr(M_{\delta,b})$ and $Z\in\Irr(M_{\gamma,b})$ write
\[
 \Bf_i[Y]=\sum_{Z'}c_{Z',Y}[Z'],\qquad
 \Be_i[Z]=\sum_{Y'}d_{Y',Z}[Y'].
\]
The two sums run over the components of $M_{\gamma,b}$ and
$M_{\delta,b}$, respectively.

The following proposition relates the crystal operators to the leading terms of the actions on cycles and top cohomology. It is analogous to Nakajima's argument for quiver varieties~\cite[Lemma~10.1]{Nakajima-KM}, with a slightly different proof using the commutator relation $[\Be_i, \Bf_i] = \Bh_i$, avoiding a further excess intersection computation.

\begin{prop}\label{prop:triangular}
Let $Y\in \Irr(M_{\delta,b}), t=\ve_i(Y)$ and suppose $\vp_i(Y)>0$. Let $Z=\tf_i(Y)$. Then the following holds. 
\begin{enumerate}
\item In $\CH_{n_\gamma}(M_{\gamma,b})$, we have
\begin{equation}\label{eq:triangular chow}
 \Bf_i[Y]=c_{Z,Y}[Z]+
   \sum_{\substack{Z'\in\Irr(M_{\gamma,b})\\\ve_i(Z')>t+1}}
                c_{Z',Y}[Z'],\qquad c_{Z,Y}\ne0.
\end{equation}
\item Let $\sigma_{i,\gamma}=(-1)^{a_i(\gamma)+b_i(\delta)}$.
In $H^{d_\delta}(M_{\delta,b},\Q)$, we have
\begin{equation}\label{eq:triangular coh}
 e_i\eta_Z=\sigma_{i,\gamma}
  \left(c_{Z,Y}\eta_Y+
      \sum_{\substack{Y'\in\Irr(M_{\delta,b})\\\ve_i(Y')<t}}
                 c_{Z,Y'}\eta_{Y'}\right).
\end{equation}
\end{enumerate}
\end{prop}

\begin{proof}
    We first determine the possible supports. By the definition of composition,
    \[\Bf_i[Y]=(-1)^{b_i(\delta)}  p_{\gamma,*}\Delta_{M_\delta}^!([Y]\times[{}^t\fP_{\gamma,\delta}]).\]
    Let $M^\circ_{\gamma, b}$ be the open subset $M_{\gamma, i}^{\leq t+1 }\cap M_{\gamma,b}$ of $M_{\gamma,b}$ and $Z^\circ = M_{\gamma, b}^\circ \cap Z$. The refined pullback $\Delta^!_{M_\delta} ([Y]\times [{}^t\f{P}_{\gamma, \delta}])$ is supported on $p_{\delta}^{-1}(Y)$. Since $\ve_i(F_U) = \ve_i(F)-1$ and $t= \ve_i(Y)$, we have the set theoretic equality on the restriction of the support
    \[ p_{\delta}^{-1}(Y)\cap p_{\gamma}^{-1}(M^\circ_{\gamma, b}) = p_{\delta}^{-1}(Y^\circ) \]
    where $Y^\circ = Y\cap M^{\leq t}_{\delta, i}$. By the bijection from Proposition~\ref{prop: pull-push} and Corollary~\ref{cor: bijection}, the closure of $p_{\gamma}(p_{\delta}^{-1}(Y^\circ))$ is $Z$. Hence the restriction of $\Bf_i[Y]$ to $M^\circ_{\gamma, b}$ is supported on $Z^\circ$:
    \[ \left(\Bf_i[Y]\right)|_{M_{\gamma, b}^\circ} = c_{Z,Y}[Z^\circ] \in \CH_{n_{\gamma}}(M_{\gamma, b}^\circ)\]
    By the localization exact sequence \cite[Proposition 1.8]{fulton}, we get 
    \begin{equation}\label{eq:triangular}
        \Bf_i [Y] = c_{Z,Y}[Z] + \sum_{\substack{ Z' \in \Irr(M_{\gamma, b}) \\ \ve_i(Z')>t+1 }}c_{Z',Y}[Z'] 
    \end{equation}
    
    It remains to show that $c_{Z,Y}\neq 0$. Consider the expansion of $\Be_i[Z]$ in $\CH_{n_\delta}(M_{\delta, b})$ and let $d_{Y,Z}$ be the coefficient of $[Y]$ in $\Be_i[Z]$. We claim that 
    \[ c_{Z,Y}d_{Y,Z}= (t+1)\vp_i(Y)\]
    In general, for each $T\in \m Z_b$ with $\varphi_i(T)>0$, denote $S= \tf_i(T)$ and define 
    \[ q(S,T) = c_{S,T}d_{T,S}\in \Q \]   
    where $c_{S,T}$ is the coefficient of $[S]$ in $\Bf_i[T]$ and $d_{T,S}$ is the coefficient of $[T]$ in $\Be_i[S]$. For each irreducible component $T$, each component in $\Be_i[T]$ has $\ve_i\geq \ve_i(T)-1$ since $\ve_i(F_U) = \ve_i(F) -1 \geq \ve_i(T)-1$ for each $F\in T$ and each one-dimensional subspace $U\subset \Hom(E_i, F)$. So, the coefficient of $[Y]$ in $\Be_i\Bf_i[Y]$ is $q(Z,Y)= c_{Z,Y}d_{Y,Z}$. 
    
    On the other hand, consider the coefficient of $[Y]$ in $\Bf_i\Be_i[Y]$. Let us call it $w$. Suppose that $t>0$. For the same reason, only components of $\Be_i[Y]$ with $\ve_i=t-1$ can contribute to $w$. By \eqref{eq:triangular} and the bijection (Corollary~\ref{cor: bijection}), the only component that contributes to $w$ is $X=\te_i(Y)$ in $\Be_i[Y]$. The same argument as before shows that $w= q(Y,X)$. When $t=0$, we have $w=0$ since every component in $\Bf_i\Be_i[Y]$ has $\ve_i\geq 1$. 
    
    Since $\Bh_i[Y]= (D_\delta\cdot C_i)[Y] = (\vp_i(Y)-\ve_i(Y))[Y]$, the commutation relation (Proposition~\ref{prop:diagonal-commutator}) applied to $[Y]$ yields 
    \[ q(Z,Y) =   \vp_i(Y) - \ve_i(Y) + \begin{cases}
    q(Y,\te_i(Y)), &t>0\\
    0, &t=0
    \end{cases} \]
    For $t=0$, we get $q(Z,Y)= \vp_i(Y)$. For $t>0$, the expression above yields
    \[ q(Z,Y) = \sum_{a=0}^t\left( \vp_i(\te_i^a(Y)) - \ve_i(\te_i^a(Y))\right) = \sum_{a=0}^t\left( \vp_i(Y) - \ve_i(Y) +2a\right) = (t+1)\vp_i(Y) \] 
    This proves the first part. 

    Since $M_{\gamma, b}$ is proper of pure dimension $n_\gamma = d_\gamma/2$, we have 
    \[ H^{d_\gamma}(M_{\gamma, b}, \Q)\cong H_{d_\gamma}(M_{\gamma, b}, \Q)^\vee \cong \CH_{n_\gamma}(M_{\gamma, b})^\vee \]
    The same holds for $M_{\delta, b}$. Let $Y'\in \Irr(M_{\delta, b})$. Write $\Bf_i[Y'] = \sum_{Z'\in \Irr(M_{\gamma, b})}c_{Z',Y'}[Z']$. Since ${}^t(\Bf_i|_{\BM_{\delta}}) = \sigma_{i,\gamma}\Be_i|_{\BM_{\gamma}}$, we have 
    \[   {}^t[Y'] \circ_B \Be_i= \sigma_{i,\gamma} \sum_{Z'\in \Irr(M_{\gamma, b})}c_{Z',Y'}{}^t[Z'] \]
    Both sides are morphisms $\BM_\gamma\to h(\{b\})$, if we apply the functor $R_b = H^0\circ i^*_b\circ \Real_B$, we get linear functionals on $H^{d_\gamma}(M_{\gamma, b}, \Q)$.  Using the compatibility between realization and composition, the left hand side becomes 
    \[ R_b({}^t[Y'])\circ R_b(\Be_i) (\eta_Z) = \langle e_i \eta_Z, [Y']\rangle \]
    On the right side, it becomes 
    \[  \sigma_{i,\gamma} \sum_{Z'\in \Irr(M_{\gamma, b})}c_{Z',Y'}R_b({}^t[Z'])(\eta_Z) =  \sigma_{i,\gamma} \sum_{Z'\in \Irr(M_{\gamma, b})}c_{Z',Y'}\langle \eta_Z, [Z']\rangle  =\sigma_{i,\gamma}c_{Z,Y'}  \]
    Hence, $\langle e_i \eta_Z, [Y']\rangle = \sigma_{i,\gamma}c_{Z,Y'}$. Now, recall that $Z=\tf_i(Y)$ with $\ve_i(Z)= t+1$. Suppose that $c_{Z,Y'}\neq 0$. If  $\ve_i(Y') \geq t$, we have 
    \[ \vp_i(Y') = \ve_i(Y')+ D_\delta\cdot C_i\geq t + D_\delta\cdot C_i = \vp_i(Y)>0,\]
    since $Y$ and $Y'$ are irreducible components of the same fiber $M_{\delta, b}$. In this case, we can apply \eqref{eq:triangular chow} to $[Y']$ and we see that $Z= \tf_i(Y')$. Hence, in general, we have 
    \[ Z= \tf_i(Y')\textrm{ or } \ve_i(Z) > \ve_i(Y')+1. \]
    In the first case, the bijection (Corollary~\ref{cor: bijection}) implies that $Y=Y'$. In the second case, we have $\ve_i(Y')< t$. Therefore, expanding $e_i\eta_Z$ in the basis $\{\eta_{Y'}\}_{Y'\in \Irr(M_{\delta, b})}$ yields \eqref{eq:triangular coh}.
\end{proof}

\begin{theorem}\label{thm:perfect basis}
    For each $b\in B$, the basis $\bm{B}_b= \{\eta_Z\}_{Z\in \m Z_b}$ of $V_b^0$ is a perfect basis. Moreover, 
    \[\ell_i(\eta_Z)=\ve_i(Z),\qquad \te_i^{\bm B_b}(\eta_Z)=
  \begin{cases}
    \eta_{\te_i Z},&\ve_i(Z)>0,\\
    0,&\ve_i(Z)=0.
  \end{cases}
\]
\end{theorem}
\begin{proof}
    Define $\te_i^{\bm{B}_b}: \bm{B}_b\to \bm{B}_b\sqcup \{0\}$ as stated. Clearly, this map is injective whenever it is nonzero, since the raising operator $\te_i$ has a partial inverse $\tf_i$. 

    Fix $Z\in \Irr(M_{\gamma, b})$ and write $\delta=\gamma-C_i$ and $s= \ve_i(Z)$. We show by induction on $s$ that 
    \[ e_i^s\eta_Z\neq 0, \quad e_i^{s+1}\eta_Z=0\]
    Suppose $s=0$. If $M_{\delta, b}=\emptyset$, then $e_i\eta_Z=0$ since the target weight space vanishes. Thus we may assume that $M_{\delta, b}\neq \emptyset$.  For each $Y'\in \Irr(M_{\delta, b})$, the same argument as in the proof of Proposition~\ref{prop:triangular}(2) yields
    \[ \langle e_i \eta_Z, [Y']\rangle = \sigma_{i,\gamma}c_{Z,Y'}\] 
    Note that 
    \[ \vp_i(Y') = \ve_i(Y') +D_\delta\cdot C_i = \ve_i(Y') + D_\gamma\cdot C_i +2 \geq 2 \]
    since $D_\gamma\cdot C_i= \vp_i(Z) - \ve_i(Z)  \geq 0$. We can then apply Proposition~\ref{prop:triangular}(1) to $Y'$, the expansion of $\Bf_i[Y']$ has terms $[Z']$ with $\ve_i(Z')\geq \ve_i(Y')+1$. Since $\ve_i(Z)= 0$, the coefficient $c_{Z,Y'}$ is zero. This holds for all $Y'$, so $e_i\eta_Z=0$. 

    Now suppose $s>0$ and set $Y=\te_i Z$. Then $\ve_i(Y) =s-1$. By Proposition~\ref{prop:triangular}(2), we have 
    \begin{equation}\label{eq: triangular eta}
        e_i\eta_Z  = b_{Z,Y}\eta_Y +w, \quad b_{Z,Y}\neq 0
    \end{equation}
    where $w$ is a linear combination of classes $\eta_{Y'}$ with $\ve_i(Y')<s-1$. By induction on $s$, $e_i^{s-1}w=0$ while $e_i^{s-1}\eta_Y\neq 0$ and $e_i^s\eta_Y=0$. Hence, 
    \[ e_i^s\eta_Z  = b_{Z,Y}e_i^{s-1}\eta_Y \neq 0 , \quad e_i^{s+1}\eta_Z = 0.  \]
    This proves $\ell_i(\eta_Z) = s = \ve_i(Z)$. Then the first condition in the definition of perfect basis is satisfied since the vanishing
    $\ell_i(\eta_Z)=0= \ve_i(Z)$ is equivalent to $\te_i (Z)=0$ by seminormality of the crystal $\m Z_b$. We also have $w\in \ker (e_i^{\ell_i(\eta_Z)-1})$ which verifies the second condition. 
\end{proof}

\begin{cor}\label{cor:perfect-basis-crystal}
There is an isomorphism of crystals: 
\[  \m C(V_b^0 , \bm{B}_b)\xrightarrow{\sim} \m Z_b, \quad \eta_Z\mapsto Z.\]
\end{cor}
\begin{proof}
    Write $\m C(V_b^0 , \bm{B}_b) = (\bm{B}_b,\wt,\te_i^{\bm{B}_b}, \tf_i^{\bm{B}_b}, \ve_i^{\bm{B}_b}, \vp_i^{\bm{B}_b} )$.  The weight maps agree by construction. Theorem~\ref{thm:perfect basis} identifies $\te_i$ with $\te_i^{\bm {B}_b}$ (hence $\tf_i$ with $\tf_i^{\bm {B}_b}$) and
    \[ \ve_i^{\bm{B}_b}(\eta_Z ) = \ell_i(\eta_Z) = \ve_i(Z)\]
    and hence $\vp_i^{\bm{B}_b} = \vp_i$. 
\end{proof}

\subsection{Highest weight components and highest weight submotives}
Recall that 
\[R_b = H^0\circ i_b^* \circ \Real_B.\]
Applying $R_b$ to the $\f{g}$-equivariant
decomposition in Proposition~\ref{prop:equivariant decomposition},
we obtain
\begin{equation}\label{eq:fiber-decomposition}
 V_b^0\cong\bigoplus_{\lambda\in\Gamma^+}
 V_\lambda\otimes_\Q R_b(\BW_\lambda).
\end{equation}
Since $R_b$ is additive, it preserves the kernel in Corollary~\ref{cor:highest weight motives} (Remark~\ref{rem: kernel}). Hence, the inclusion $\BW_\lambda \hookrightarrow \BM_{-\lambda}$ identifies the multiplicity
space $R_b(\BW_\lambda)$ with the space of highest weight vectors 
\[
 (V_b^0)^+[\lambda]=
 \{v\in V_b^0[\lambda]\mid e_iv=0\text{ for every }i\in I\}.
\]
Since $\ell_i(\eta_Z) = \ve_i(Z)$ by Theorem~\ref{thm:perfect basis}, 
each highest weight component $Z\in \m H_{b,\lambda}$ gives a highest weight vector $\eta_Z\in (V_b^0)^+[\lambda]$. We now show that these vectors span the whole multiplicity space.
\begin{theorem}\label{thm: highest-motive-fiber}
 For each $\lambda\in \Gamma^+$, the space of highest weight vectors  of weight $\lambda$ in $V_b^0$ is given by 
\[ (V_b^0)^+ [\lambda] = \bigoplus_{ Z\in \m H_{b, \lambda}} \Q \eta_{Z} \subset H^{d_{-\lambda}}(M_{-\lambda,b},\Q).\]    
Moreover, $\m H_{b, \lambda}\neq \emptyset$ if and only if $b\in B_{-\lambda}$. 
\end{theorem}
\begin{proof}
    By Theorem~\ref{thm:perfect basis}, $\bm{B}_b$ is a perfect basis. Then it follows from \cite[Claim 5.32]{Berenstein-Kazhdan} that the set $\{\eta_Z\mid Z\in\m H_b\}$ also spans $(V^0_b)^+$. Taking the subspace of weight $\lambda$ yields the first claim. 
    Finally, $K_\lambda=\Real_B(\BW_\lambda)$ is supported on $B_{-\lambda}$ and contains $\Q_{B_{-\lambda}}$ as a direct summand by Lemma~\ref{lem:constant-summand}. Hence, 
    \[ \m H_{b,\lambda}\neq \emptyset \iff (V_b^0)^+[\lambda]\neq 0 \iff H^0(i_b^*K_{\lambda})\neq 0\iff b\in B_{-\lambda} .\]
\end{proof}

As a consequence, we obtain the following refinement of Corollary~\ref{cor:lower-bound}.
\begin{cor}\label{cor:fiber-crystal}
    For every $b\in B$, we have 
    \[ \# \Irr(M_{0,b}) = \sum_{\lambda \in \Gamma^+} \#\m H_{b, \lambda}\dim V_{\lambda}[0]. \]
\end{cor}
\begin{proof}
    By the proof of Theorem~\ref{thm: highest-motive-fiber}, the set $\{\eta_H\mid H\in \m H_{b,\lambda}\}$ forms a basis of $(V_b^0)^+[\lambda]$. 
    Taking the zero-weight space in the isotypic decomposition of $V_b^0$, we obtain
    \[ \#\Irr(M_{0,b}) = \dim V_b^0[0] = \sum_{\lambda\in \Gamma^+}\dim(V_b^0)^+[\lambda]\dim V_\lambda[0] = \sum_{\lambda\in \Gamma^+}\#\m H_{b, \lambda}\dim V_{\lambda}[0].  \]
\end{proof}

For each dominant integral weight $\lambda$, the irreducible representation
$V_\lambda$ admits a perfect basis $\bm{B}_\lambda$
\cite[Lemma~5.50]{Berenstein-Kazhdan}. Since its highest weight space is one-dimensional, the associated
crystal $\m C(V_\lambda,\bm{B}_\lambda)$ is independent of the
choice of perfect basis up to isomorphism
\cite[Corollary~5.39]{Berenstein-Kazhdan}. The resulting crystal is isomorphic to the usual highest
weight crystal arising from Kashiwara's global crystal basis
\cite[Remark~5.58]{Berenstein-Kazhdan}. We denote this highest
weight crystal by $\m C(\lambda)$ and its unique highest weight
element by $u_\lambda$.

\begin{cor}\label{cor:standard-crystals}
There is a unique isomorphism of crystals
\[
 \bigsqcup_{H\in\m H_b}\m C(\wt(H))\xrightarrow{\sim}\m Z_b
\]
sending $(H, u_{\wt(H)})$ to $H$. 
\end{cor}
\begin{proof}
By Theorem~\ref{thm: highest-motive-fiber}, the vectors
$\{\eta_H\}_{H\in\m H_b}$ form a basis of the highest weight
space $(V_b^0)^+$. Hence, by highest weight theory, we have
\[
    V_b^0 = \bigoplus_{H\in\m H_b} V_H,
    \qquad
    V_H := U(\f{g})\eta_H \cong V_{\wt(H)}.
\]
For each $H\in\m H_b$, choose a perfect basis $\bm{B}_H$
of $V_H$ containing $\eta_H$, rescaling if necessary.
Their disjoint union
$\bm{B}'_b := \bigsqcup_{H\in\m H_b}\bm{B}_H$
is a perfect basis of $V_b^0$ with associated crystal
\[
    \m C(V_b^0,\bm{B}'_b)
    \cong \bigsqcup_{H\in\m H_b}\m C(\wt(H)).
\]
Since $\bm{B}'_b$ and $\bm{B}_b$ have the same highest weight
vectors, \cite[Theorem~5.37]{Berenstein-Kazhdan} yields
an isomorphism of crystals 
\[
    \m C(V_b^0,\bm{B}'_b)
    \xrightarrow{\sim}
    \m C(V_b^0,\bm{B}_b)
\]
fixing each $\eta_H$. Composing with the isomorphism of Corollary~\ref{cor:perfect-basis-crystal}, we obtain the desired isomorphism sending $(H,u_{\wt(H)})$ to $H$. Uniqueness follows since every vertex of a highest weight crystal is obtained from its highest weight element by successive applications of the lowering operators.
\end{proof}

\printbibliography

\end{document}